\documentclass[11pt]{article}

\usepackage[a4paper,hmargin=27mm,vmargin=26mm]{geometry}

\usepackage[T1]{fontenc}
\usepackage{lmodern,amsmath,amssymb,amsthm,mathtools,microtype}
\usepackage{array,booktabs,tabularx,tikz}

\usepackage{hyperref}
\usepackage{enumitem}

\hypersetup{pdftitle={κ-computable numberings and their Rogers semilattices},
  pdfauthor={Nikolay Bazhenov, Manat Mustafa, Nuraly Yerimbet},
  pdfsubject={Rogers semilattices and higher computability}}

\setlist{topsep=4pt,itemsep=2pt}
\setlist[enumerate,1]{label=(\arabic*),beginpenalty=10000}

\newtheorem{theorem}{Theorem}[section]
\newtheorem{lemma}[theorem]{Lemma}
\newtheorem{proposition}[theorem]{Proposition}
\newtheorem{corollary}[theorem]{Corollary}
\newtheorem{fact}[theorem]{Fact}
\theoremstyle{definition}
\newtheorem{definition}[theorem]{Definition}
\newtheorem{example}[theorem]{Example}
\theoremstyle{remark}
\newtheorem{remark}[theorem]{Remark}

\newcommand{\A}{\mathcal A}
\newcommand{\C}{\mathcal C_\kappa}
\newcommand{\R}{\mathcal R_\kappa}
\newcommand{\E}{\mathcal E_\kappa}
\newcommand{\Com}{\operatorname{Com}_\kappa}
\newcommand{\Ceers}{\mathrm{Ceers}_\kappa}
\newcommand{\IN}{\mathcal I_N}
\newcommand{\Id}{\mathrm{Id}}
\newcommand{\ran}{\operatorname{ran}}
\newcommand{\pair}[1]{\langle #1\rangle}
\newcommand{\kle}{\leq}
\newcommand{\nle}{\nleq}
\newcommand{\om}[1]{\ne #1}
\newcommand{\degof}[1]{\operatorname{deg}(#1)}
\newcommand{\ce}{\ensuremath{\kappa}\nobreakdash-c.e.}
\newcommand{\comp}{\ensuremath{\kappa}\nobreakdash-computable}
\newcommand{\fin}{\ensuremath{\kappa}\nobreakdash-finite}
\newcommand{\pfpart}[1]{\par\smallskip\noindent\emph{#1.}\enspace}

\title{\comp\ numberings and their Rogers semilattices}
\author{Nikolay Bazhenov, Manat Mustafa, Nuraly Yerimbet}
\date{\today}

\begin{document}
\maketitle
\begin{abstract}
Let $\kappa$ be an uncountable regular cardinal. We initiate a systematic
study of the Rogers semilattices of \comp\ families of \ce\ sets. We exhibit a first-order
sentence which holds in the Rogers semilattice of the family of all c.e.\
subsets of $\omega$ and fails in the Rogers semilattice of every \comp\
family. Let $\mathbf a$ be a non-greatest degree in the Rogers semilattice
of a \comp\ family. We embed the upper semilattice of \ce\ sets under
inclusion into the upper cone of $\mathbf a$, preserving binary joins. A nonempty set of fewer than $\kappa$
degrees in the image has a meet in the Rogers semilattice if and only if
it has a least element. We characterize the families of size less than
$\kappa$ which admit a principal \comp\ numbering. For the family of all
\ce\ sets we give sufficient conditions for an equivalence relation to be
the numeration equivalence of a \comp\ numbering. We also describe the principal
ideals generated by the degrees of certain negative numberings of
this family. Each such ideal has either one or $\kappa$ minimal
elements. In the classical case the degree of a numbering with a
numeration equivalence of the same form can generate an ideal with
exactly two minimal elements.
\end{abstract}

\begingroup\small
\noindent\textbf{Keywords.} Rogers semilattices, Friedberg numberings,
$\kappa$-ceers, $\alpha$-recursion.

\smallskip
\noindent\textbf{2020 Mathematics Subject Classification.}
Primary 03D45. Secondary 03D60, 03D25,~03D30.\par
\endgroup

\section{Introduction}

Ershov asked whether the Rogers semilattice of a computable family of
c.e.\ sets, if it has more than one element, can be finite and whether
it can be a lattice. Both questions have negative answers, by results of
Khutoretskii~\cite[Corollary~1]{Khutoretskii1971} and
Selivanov~\cite[Theorem~1]{Selivanov1976}, respectively.

We study these questions in the setting of higher computability used by
Andrews, Lempp, Mustafa and Schweber~\cite{ALMS2022} in their work on
\ce\ equivalence relations. For earlier work on positive, negative and
Friedberg numberings over admissible sets, see~\cite{KPF2020,KPF2023,Li2013,Puzarenko2026}.
For \comp\ families both questions again
have negative answers, by Theorem~\ref{main}. On the other hand, the
Rogers semilattices of the family of all c.e.\ sets and of the family of
all \ce\ sets are not elementarily equivalent (Theorem~\ref{elementary}).

Throughout, $\kappa$ is an uncountable regular cardinal and $L$ is
G\"odel's constructible universe. Write $\C$ for the family of all
\ce\ sets, $\E$ for $(\C,\subseteq)$ and $\mathcal C_\omega$ for the
family of all c.e.\ subsets~of~$\omega$.

\begin{definition}\label{regular}
A \emph{numbering} of a nonempty family $\A$ of subsets of $\kappa$ is a
map $\alpha$ from $\kappa$ onto $\A$. Following Badaev and
Goncharov~\cite[Definition~2.5]{BadaevGoncharov2000}, we say that $\alpha$
is \emph{\comp} if its \emph{universal set}
\[
                  G_\alpha=\{(m,x)\in\kappa^2:x\in\alpha(m)\}
\]
is \ce{} A family admitting such
a numbering is called \emph{\comp}.

For numberings $\alpha$ and $\beta$ of $\A$, we say that $\alpha$ is
\emph{reducible} to $\beta$ (written $\alpha\leq\beta$) if there is a total
\comp\ function $f\colon\kappa\to\kappa$ so that $\alpha(m)=\beta(f(m))$
for every $m<\kappa$.
\end{definition}

The degrees of the \comp\ numberings of $\A$ form an upper semilattice,
the \emph{Rogers semilattice} $\R(\A)$ (Definition~\ref{numberdefs}).
We consider only \comp\ families.

\begin{theorem}[Main Theorem]\label{main}
Let $\mathbf a,\mathbf b\in\R(\A)$ with $\mathbf b\nleq\mathbf a$.
Then there is an order embedding $X\mapsto\mathbf d_X$ of $\E$ into
$\R(\A)$ with the following properties.
\begin{enumerate}
\item $\mathbf d_\varnothing=\mathbf a$ and $\mathbf b\nleq\mathbf d_\kappa$.
\item $\mathbf d_{X\cup Y}=\mathbf d_X\vee\mathbf d_Y$. More generally, if
$\varnothing\ne\mathcal F\subseteq\C$, $\mathcal F\in L$ and $|\mathcal F|<\kappa$,
then $\mathbf d_{\bigcup\mathcal F}=\bigvee_{X\in\mathcal F}\mathbf d_X$.
\item Let $\varnothing\ne\mathcal F\subseteq\C$ have size less than
$\kappa$ (we do not assume that $\mathcal F\in L$). Then the degrees
$\mathbf d_X$, $X\in\mathcal F$, have a meet in $\R(\A)$ if and only if
$\mathcal F$ has a least member under inclusion. If $\mathcal F$ has no
least member, then the set of common lower bounds of these degrees has
no maximal element.
\item If, in addition, $\mathcal F\in L$ and $\mathcal F$ has no least
member, then the set of common lower bounds has cofinality $\kappa$ and
contains a continuous strictly increasing cofinal chain of order~type~$\kappa$.
\end{enumerate}
\end{theorem}

We call an increasing chain $(\mathbf c_\xi)_{\xi<\kappa}$ in $\R(\A)$
\emph{continuous} if, for every nonzero limit ordinal $\lambda<\kappa$,
$\mathbf c_\lambda$ is the least upper bound in $\R(\A)$ of the degrees
$\mathbf c_\xi$ for $\xi<\lambda$.

Khutoretskii~\cite[Theorem]{Khutoretskii1971} proved that if $\mu$ and
$\nu$ are computable numberings of the same family of c.e.\ sets and
$\mu\nle\nu$, then the family has a computable numbering $\tau$ with
$\nu<\tau$ and $\mu\nle\tau$. Theorem~\ref{main} gives the analogue for
\comp\ numberings. Indeed, taking $\mathbf a$ and $\mathbf b$ to be the
degrees of $\nu$ and $\mu$, respectively, we have $\mathbf a<\mathbf d_X$
and $\mathbf b\nle\mathbf d_X$ for every nonempty $X\in\C$.

For incomparable \ce\ sets $X$ and $Y$, the degree $\mathbf d_{X\cap Y}$
is the greatest lower bound of $\mathbf d_X$ and $\mathbf d_Y$ in the
image of the embedding. In $\R(\A)$ the common lower bounds of these
two degrees contain a strictly increasing chain of length $\kappa$
starting with $\mathbf d_{X\cap Y}$. The same holds for the degrees
$\mathbf d_{\omega\setminus n}$, $n<\omega$, with $\mathbf d_\varnothing$
as the first term of the chain.

\begin{corollary}\label{global}
Every $\R(\A)$ has cardinality $1$ or $\kappa$. Above any non-greatest
degree there are $\kappa$ many pairwise incomparable degrees, no two of
which have a meet.
\end{corollary}
\begin{proof}
There are only $\kappa$ many \ce\ binary relations. If $\R(\A)$ has at
least two elements, at least one of them is not greatest. Given any
non-greatest degree $\mathbf a$, choose $\mathbf b\nleq\mathbf a$ and apply
Theorem~\ref{main} to the singleton subsets of $\kappa$.
\end{proof}

This answers both of Ershov's questions negatively for \comp\ families.
For a computable family $\mathcal F$ of c.e.\ subsets of $\omega$, let
$\mathcal R_\omega(\mathcal F)$ denote its classical Rogers semilattice,
where the reductions are computable functions from $\omega$ to $\omega$.

\begin{theorem}\label{elementary}
There is a sentence in the language of partial orders which holds in both
\[
 \mathcal R_\omega(\{\varnothing,\{0\}\})
       \quad\text{and}\quad \mathcal R_\omega(\mathcal C_\omega)
\]
and fails in $\R(\A)$ for every \comp\ family $\A$. In particular,
$\mathcal R_\omega(\mathcal C_\omega)$ and $\R(\C)$ are not elementarily
equivalent.
\end{theorem}

The sentence in Theorem~\ref{elementary} concerns the ordering of the
degrees $x$ with $a\leq x\leq b,c$, where $a$ is a common lower bound of
$b$ and $c$.
In the classical case this ordering can have type
$\omega$, as in Ershov's example~\cite[Example~2]{Ershov2006}. In
$\R(\A)$, if these degrees form a chain with no greatest element, then
some element of the chain other than $a$ has no immediate predecessor.
Indeed, we can choose in $L$ a strictly increasing $\omega$-sequence in
this chain. Its join belongs to the chain and has no immediate predecessor
there. The existence of the join follows from the fact that every
constructible countable sequence of reduction indices belongs to
$L_\kappa$.

There is a further contrast if we keep the family $\mathcal C_\omega$
fixed and change only the numberings and the reductions. The semilattice
$\mathcal R_\omega(\mathcal C_\omega)$ has a greatest element and no
least element, whereas $\R(\mathcal C_\omega)$ has a least element and no
greatest element.

Section~\ref{basic} contains the preliminaries on $\kappa$-computability.
In Section~\ref{sec:cone} we prove Theorems~\ref{main} and~\ref{elementary}.
If $\mathcal F\notin L$, the cofinality assertion in
Theorem~\ref{main}(4) can fail (Example~\ref{ex:cut}).

In Section~\ref{sec:small} we study $\R(\A)$ for $|\A|<\kappa$,
in particular for $\A=\mathcal C_\omega$. For such families the
isomorphism type of $\R(\A)$ is determined by the isomorphism type of
$(\A,\subseteq)$ in $L$. Moreover, $\A$ has a principal \comp\ numbering
if and only if every nonempty constructible chain in $\A$ has a supremum
in $\A$ (Theorem~\ref{principal}). This supremum need not be the union
of the chain.
We give two families of order type $\omega+1$ under inclusion, both of
which have principal \comp\ numberings, although only one has a principal
computable numbering. For families of size $\kappa$ the inclusion
ordering need not determine whether a principal numbering exists.
In Theorem~\ref{twochains} we give two families of this size, one the
image of the other under a permutation of $\kappa$, exactly one of
which admits a principal numbering.

The \emph{kernel} (or \emph{numeration equivalence}) of a numbering
$\alpha$ is the equivalence relation
$\theta_\alpha=\{(x,y):\alpha(x)=\alpha(y)\}$. Write $\Id$ for equality
on $\kappa$. For $\kappa$-ceers and the uniform join $\oplus$ see
Definitions~\ref{ceers} and~\ref{relnotation}. In Section~\ref{all}
we show that for every $\kappa$-ceer $E$, the relation
$E\oplus\Id$ is the kernel of $\kappa$ many
\comp\ numberings of $\C$ whose degrees generate pairwise disjoint
principal ideals. The summand $\Id$ cannot in general be omitted, even
if $E\equiv E\oplus\Id$ (Proposition~\ref{presentation}).

For $N\subseteq\kappa$ let $F_N$ be the equivalence relation on
$\kappa\times 2$ whose only nonsingleton classes are the pairs
$\{(x,0),(x,1)\}$ for $x\in N$. We use the analogous notation for
$N\subseteq\omega$.

\begin{theorem}\label{countcontrast}\leavevmode
\begin{enumerate}
\item Let $\alpha$ be a \comp\ numbering of $\C$ with kernel
$F_N\oplus\Id$, where $N$ is co-\ce{} Then the number of minimal degrees below
or equal to $\degof{\alpha}$ is one if $N$ is \comp\ and $\kappa$
otherwise. Each of these degrees contains a \comp\ Friedberg numbering.
\item For some co-c.e.\ set $N$ there is a computable numbering of
$\mathcal C_\omega$ with kernel $F_N\oplus\Id$ whose degree generates a
three-element ideal with two minimal degrees.
\end{enumerate}
\end{theorem}

For (1) we prove that if $N$ is co-\ce\ and is not \comp, then there is a
uniformly \comp\ partition $(P_i)_{i<\kappa}$ of $\kappa$ such that none of
the sets $N\cap P_i$ is \comp\ (Lemma~\ref{splitnoncomp}). In
Section~\ref{ideals} we describe the principal ideal generated by the degree
of any \comp\ numbering of $\C$ with kernel $F_N\oplus\Id$ and prove
Theorem~\ref{countcontrast}. For other choices of $N$ we obtain
minimal numberings which are neither positive nor negative, and principal
ideals without minimal elements. In each of the latter ideals every degree
is the greatest element of a copy of $\E$ in which binary joins and meets
are computed in $\R(\C)$ (Theorem~\ref{no-min}). In the image of the
embedding in Theorem~\ref{main}, no two incomparable degrees have a
meet in $\R(\A)$.

\section{Basic notions of \texorpdfstring{$\kappa$}{kappa}-computability}
\label{basic}

We recall the conventions of Andrews, Lempp, Mustafa and
Schweber~\cite[Definition~1.5]{ALMS2022}. In the terminology of
$\alpha$-recursion theory (see Sacks~\cite{Sacks1990}), the notions of
\fin, \ce\ and \comp\ below are those of $\alpha$-finite,
$\alpha$-r.e.\ and $\alpha$-recursive, respectively, for $\alpha=\kappa$.

\begin{definition}\label{compute}\leavevmode
\begin{enumerate}
\item A subset of $L_\kappa$ is \emph{\fin} if it belongs to $L_\kappa$.
\item A relation on $\kappa$ is \emph{$\kappa$-computably enumerable} (\ce)
if it is $\Sigma_1$-definable over $L_\kappa$, with parameters from
$L_\kappa$. It is \emph{co-\ce} if its complement is \ce{}
\item A partial function from $\kappa$ to $\kappa$ is \emph{partial \comp}
if its graph is \ce{} If the function is total we call it \emph{\comp}. A
set is \emph{\comp} if its characteristic function is \comp.
\end{enumerate}
\end{definition}

We carry out all constructions in $L$, but we also consider families
of numberings which need not belong to $L$. We use the following facts
(cf.~\cite[Convention~1.3 and Lemma~1.4]{ALMS2022}).

\begin{lemma}\label{L}\leavevmode
\begin{enumerate}
\item In $L$, $\kappa$ is an uncountable regular cardinal and
$H_\kappa=L_\kappa$.
\item For $X\in L$, the assertion $|X|<\kappa$ is absolute between $L$ and
$V$. In particular, a constructible subset of $L_\kappa$ is \fin\ if and
only if it has size less than $\kappa$ in $V$.
\item The \ce\ relations, the partial \comp\ functions and the
\comp\ numberings are the same in $L$ and in $V$.
\item For \comp\ numberings, equality of ranges and reducibility are
absolute between $L$ and $V$. Thus $L$ and $V$ have the same Rogers
semilattice for each \comp\ family.
\end{enumerate}
\end{lemma}
\begin{proof}
(1) A cofinal map from a smaller ordinal in $L$ would still be cofinal in
$V$. Working in $L$, suppose that $x$ has hereditary cardinality less than
$\kappa$. For a sufficiently large limit ordinal $\theta$ take $M\prec L_\theta$
of size less than $\kappa$ containing $x$ and every member of its
transitive closure. By condensation the transitive collapse of $M$ is some
$L_\rho$ with $\rho<\kappa$. The collapse fixes $x$. The other inclusion
follows from the sizes of the levels of $L$.

(2) In $L$ there is either an injection of $X$ into an ordinal below
$\kappa$ or an injection of $\kappa$ into $X$. In either case the map is
also an injection in $V$. For the second assertion use (1) and regularity in $L$.

(3) The structure $(L_\kappa,\in)$ and the parameters in
Definition~\ref{compute} are the same in both universes. A numbering
$\alpha$ is determined by $G_\alpha$.

(4) The ranges of $\alpha$ and $\beta$ coincide if and only if every
value of either numbering is a value of the other. By (3), $L$ and $V$
agree on the values of both numberings. Moreover, the \comp\ functions
over which we quantify in the definition of reducibility are the same
in both universes.
\end{proof}

Every constructible sequence of fewer than $\kappa$ indices belongs to
$L_\kappa$, so we can use it as a parameter even if the indices were
not chosen uniformly. An arbitrary set of fewer than $\kappa$ indices
need not belong to $L$. This is why we assume $\mathcal F\in L$ in
parts (2) and (4) of Theorem~\ref{main} and consider constructible chains
in Theorem~\ref{principal}. See Example~\ref{ex:cut} and the discussion
following Example~\ref{finiteord}.

\subsection{Indices and stages}
\label{indices}

Fix a \comp\ pairing function $\pair{\cdot,\cdot}$ on $\kappa$ with
\comp\ projections. As usual we transfer our notions of computability to
$L_\kappa$ using an effective enumeration of $L_\kappa$. We let $W_e$
denote the $e$th \ce\ set and $\varphi_e$ the $e$th partial
\comp\ function. To enumerate the \ce\ sets, we code formulas
$\exists u\,\theta(x,u,\bar p)$ together with their parameters $\bar p$,
where all quantifiers in $\theta$ are bounded. For partial functions we
use formulas $\exists u\,\theta(x,y,u,\bar p)$ of the same form. On input
$x$ we search a fixed effective enumeration of $\kappa\times L_\kappa$
and return $y$ for the first pair $(y,u)$ satisfying
$\theta(x,y,u,\bar p)$. We use the analogous
enumerations for relations of several arguments.

Inserting parameters into formulas gives the parameter theorem (the
$s$-$m$-$n$ theorem). In particular, for any numbering $\alpha$,
\[
 \alpha\text{ is \comp}\quad\Longleftrightarrow\quad
 (\exists f\text{ \comp})(\forall m<\kappa)\,[\alpha(m)=W_{f(m)}].
\]
\begin{definition}\label{indicesdef}
If $\alpha(m)=A$, we call $m$ an \emph{$\alpha$-index} of $A$. The
\emph{index set} of $A$ with respect to $\alpha$ is $\alpha^{-1}(\{A\})$.
By an \emph{index of the numbering} $\alpha$ we mean an index of
$G_\alpha$.

A sequence $(A_i)_{i<\lambda}$ of subsets of $\kappa$, where
$\lambda\leq\kappa$, is \emph{uniformly \ce} if $\{(i,x):i<\lambda,\ x\in A_i\}$
is \ce{}
\end{definition}

We use increasing, uniformly \comp\ approximations $W_{e,s}$, $s<\kappa$,
by \fin\ sets. For sets and relations we may restrict the inputs to $s$
and search for witnesses in $L_s$ once the parameters belong to $L_s$.
For $\varphi_{e,s}(x)$, with $x<s$, we examine the first $s$ pairs in
the fixed enumeration of $\kappa\times L_\kappa$. We take the first pair
$(y,u)$ satisfying $\theta(x,y,u,\bar p)$ and put $\varphi_{e,s}(x)=y$.
If there is no such pair, or if $x\geq s$, we leave $\varphi_{e,s}(x)$
undefined. Thus once a computation converges its value never changes,
even if several pairs satisfy the formula. For limit $s$ and all $t<s$
we have $W_{e,t}\subseteq W_{e,s}$ and $\varphi_{e,t}\subseteq\varphi_{e,s}$.
We shall use the following facts.
\begin{enumerate}
\item If $W$ is \ce\ and $\delta<\kappa$, then $W_s\cap\delta=W\cap\delta$
for all sufficiently large $s$. Indeed, by regularity the stages at
which the elements of $W\cap\delta$ are enumerated are bounded in
$\kappa$. Again by regularity, there is a common bound for fewer than
$\kappa$ many such sets.
\item For a \fin\ set $F\subseteq\kappa$, the condition $F\subseteq W_e$
is uniformly \ce{} It holds if and only if $F\subseteq W_{e,s}$ for
some $s<\kappa$. More generally, the conjunction of a \fin\ sequence
of uniformly \ce\ conditions is uniformly \ce{}
\item Every nonempty \ce\ set $W$ is the range of a \comp\ function.
Let $a$ be the first element enumerated into $W$. Put $f(\pair{s,x})=x$
if $x\in W_s$, and $f(\pair{s,x})=a$ otherwise. If $|W|=\kappa$, we
obtain a \comp\ bijection from $\kappa$ onto $W$ by listing the new
elements at each stage in increasing order. We use this order throughout
when referring to the first element enumerated into a set.
\end{enumerate}

In our constructions we verify that each search carried out within a
stage terminates. A strategy waiting for a computation to converge
uses the current approximation whenever it acts. By Lemma~\ref{L}(2),
the history of the construction up to any
stage $s<\kappa$ is \fin. At a limit stage the state of the construction
can be computed from this history. An element is enumerated if and only
if some initial segment of the construction, together with witnesses for
the searches made in it, shows that the element was enumerated. Since we
can check this with bounded quantifiers, the resulting relation is \ce{}

\begin{definition}\label{separation}
For $X,Y\subseteq\kappa$ we say that $X$ is \emph{many-one reducible} to
$Y$, written $X\leq_m Y$, if $X=f^{-1}(Y)$ for some total \comp\ function
$f$. We write $\mathbf M_\kappa$ for the upper semilattice of $m$-degrees
of the nonempty proper \ce\ subsets of $\kappa$.

Following~\cite[Definition~2.13]{BadaevGoncharov2000}, we say that $X$ is
\emph{effectively separable from} $Y$ if some \ce\ set contains $X$ and is
disjoint from $Y$.
\end{definition}

Let $K=\{e<\kappa:\varphi_e(e)\mathord\downarrow\}$ be the diagonal halting
set, with stage approximations $K_s$. The set $K$ is \ce{} If it were
\comp, there would be an index $d$ for the partial function with value
$0$ on $\kappa\setminus K$ and undefined on $K$. But then
\[
 d\in K\quad\Longleftrightarrow\quad\varphi_d(d)\mathord\downarrow
 \quad\Longleftrightarrow\quad d\notin K,
\]
a contradiction. Thus effective separability is not symmetric.
The set $K$ is effectively separable from $\kappa\setminus K$, but
$\kappa\setminus K$ is not effectively separable from $K$.
Moreover, $K$ is $m$-complete. To reduce $W_e$ to
$K$, map $x$ to an index of the partial function which is constantly $0$
if $x\in W_e$ and nowhere defined otherwise. We obtain such an index
uniformly in $e,x$ by the parameter theorem.

\subsection{Sums of numberings}
\label{sec:sums}

We use the following convention for the two columns of a sum, as
in~\cite[Definition~2.1(4)]{ALMS2022}. Write $\xi=\delta+n$ with $\delta$
zero or a limit ordinal and $n<\omega$. The $\xi$th even and odd ordinals
are $\delta+2n$ and $\delta+2n+1$, respectively. We denote them by
$\operatorname{ev}(\xi)$ and $\operatorname{od}(\xi)$.

\begin{definition}\label{numberdefs}
Write $\Com(\A)$ for the class of \comp\ numberings of $\A$.
\begin{enumerate}
\item Two numberings of $\A$ are \emph{equivalent}, written
$\alpha\equiv\beta$, if $\alpha\leq\beta$ and $\beta\leq\alpha$. For
$\alpha\in\Com(\A)$ its \emph{Rogers degree} $\degof{\alpha}$ is its
equivalence class. Thus $\R(\A)=(\Com(\A)/{\equiv},\leq)$.
\item A numbering $\alpha\in\Com(\A)$ is \emph{principal} (or
\emph{universal}) if $\beta\leq\alpha$ for every $\beta\in\Com(\A)$, i.e.,
if $\degof{\alpha}$ is greatest in $\R(\A)$ \cite[Definition~1.4]{BGS2003}.
\item The \emph{direct sum} $\alpha\oplus\beta$ is defined by
\[
  (\alpha\oplus\beta)(\operatorname{ev}(\xi))=\alpha(\xi),\qquad
  (\alpha\oplus\beta)(\operatorname{od}(\xi))=\beta(\xi).
\]
More generally, for a sequence
$(\alpha_i)_{i<\lambda}$ of numberings of $\A$, $0<\lambda\leq\kappa$, the
sum $\bigoplus_{i<\lambda}\alpha_i$ assigns to $(i,x)$ the set
$\alpha_i(x)$, using a fixed \comp\ bijection of $\kappa$ with
$\lambda\times\kappa$.
\item The sequence is \emph{uniformly \comp} if the sets $G_{\alpha_i}$ are
uniformly \ce, i.e., if $\{(i,m,x):i<\lambda,\ x\in\alpha_i(m)\}$ is \ce{}
Equivalently, its direct sum is \comp.
\item As in the classical case (see, e.g.,~\cite[Section~2]{Imamura2020}),
$(\alpha_i)_{i<\kappa}$ is \emph{independent} if
$\alpha_i\nleq\bigoplus_{j\ne i}\alpha_j$ for every $i<\kappa$.
\end{enumerate}
\end{definition}

Any two terms of an independent sequence are incomparable. We will also
consider the stronger condition that, for every $i$, the numberings
$\alpha_i$ and $\bigoplus_{j\ne i}\alpha_j$ have no common lower~bound.

A family of degrees in $\R(\A)$ is \emph{constructible} if it belongs to
$L$. Equivalently, it is the set of degrees represented by a constructible
set of indices of numberings in $\Com(\A)$. Indeed, given the family in
$L$, take the least index representing each degree. For the converse use
Lemma~\ref{L}(4).

\begin{lemma}\label{joins}
Let $\A$ be a \comp\ family.
\begin{enumerate}
\item If $(p_i)_{i<\lambda}$ is a nonempty \fin\ sequence of indices of
numberings $\alpha_i\in\Com(\A)$, then $\degof{\bigoplus_{i<\lambda}\alpha_i}$
is the least upper bound in $\R(\A)$ of the degrees
$\degof{\alpha_i}$, $i<\lambda$.
\item Let $\mathcal B$ be the set of all common lower bounds of a
constructible family of degrees in $\R(\A)$, and suppose that $\mathcal B$
is nonempty. Then either $\mathcal B$ has a greatest element or $\mathcal B$ has
cofinality $\kappa$ and contains a continuous strictly increasing cofinal
$\kappa$-sequence starting at any given element of $\mathcal B$.
\end{enumerate}
\end{lemma}
\begin{proof}
(1) Each $\alpha_i$ reduces to the sum by mapping $x$ to $(i,x)$. If every
$\alpha_i$ reduces to $\beta$, choose in $L$ an index $e_i$ for each such
reduction. The sequence of these indices belongs to $L_\kappa$, so
$(i,x)\mapsto\varphi_{e_i}(x)$ is a \comp\ reduction of the sum to $\beta$.

(2) Suppose that $\mathcal B$ has no greatest element. Working in $L$, list
$\mathcal B$ as $(\mathbf b_\xi)_{\xi<\kappa}$, allowing repetitions. We
can do this since there are only $\kappa$ many indices of numberings. Start
with the given $\mathbf c_0\in \mathcal B$. Since $\mathcal B$ is
closed under binary joins, a maximal element of $\mathcal B$ would be
greatest. We may therefore choose $\mathbf c_{\xi+1}\in \mathcal B$
strictly above $\mathbf c_\xi\vee\mathbf b_\xi$. At a nonzero limit
$\lambda<\kappa$, let $\mathbf c_\lambda=\bigvee_{\xi<\lambda}\mathbf c_\xi$.
To apply (1), choose in $L$ a sequence of indices for numberings
representing the $\mathbf c_\xi$, $\xi<\lambda$. The join is again a common lower bound.

The sequence is still continuous and cofinal in $V$ since the ordering and
the set $\mathcal B$ are absolute. By regularity, every subset of
$\mathcal B$ of size less than $\kappa$, constructible or not, is bounded
by one term of the sequence and hence cannot be cofinal.
\end{proof}

For a uniformly \comp\ sequence of length $\kappa$ the sum still gives an
upper bound. The proof of (1) does not show that this is the least
upper bound, since a sequence of $\kappa$ reduction indices is not \fin.

\begin{definition}\label{sums}
Fix $\nu\in\Com(\A)$ and a uniformly \comp\ sequence
$(\gamma_i)_{i<\kappa}$ in $\Com(\A)$. Let $*$ be a symbol distinct
from all ordinals below $\kappa$. We code $(*,x)$ by $\pair{0,x}$ and
$(i,x)$ by $\pair{i+1,x}$ for $i<\kappa$. For $X\in\C$ the set of pairs
$(\{*\}\cup X)\times\kappa$ is \ce\ and has size $\kappa$. Thus,
uniformly in an index for $X$, we obtain a \comp\ bijection
\[
  \iota_X\colon\kappa\longrightarrow(\{*\}\cup X)\times\kappa.
\]
Its inverse is partial \comp\ with domain $(\{*\}\cup X)\times\kappa$.
Define the numbering $D_X$ by
\[
 D_X(m)=
 \begin{cases}
   \nu(x)      &\text{if }\iota_X(m)=(*,x),\\
   \gamma_i(x) &\text{if }\iota_X(m)=(i,x),\ i\in X.
 \end{cases}
\]
We shall often specify an index $m$ of $D_X$ by the corresponding pair
$\iota_X(m)$.
Write $D_{\om i}$ for $D_{\kappa\setminus\{i\}}$. We fix $\iota_\kappa$
and, uniformly in $i$, $\iota_{\kappa\setminus\{i\}}$. These bijections
do not depend on $\nu$ or on $(\gamma_i)_{i<\kappa}$.
\end{definition}

Clearly the degree of $D_X$ is independent of the choice of bijection, and
$X\subseteq Y$ implies $D_X\leq D_Y$. We also have $D_{X\cup Y}\equiv D_X\oplus D_Y$.
To reduce $D_{X\cup Y}$ to $D_X\oplus D_Y$, send $(*,x)$ to its copy
in $D_X$. Given $(i,x)$ with $i\in X\cup Y$, wait for $i$ to enter
one of $X$ and $Y$ and use the corresponding summand.
The same argument applies to the union of a nonempty family of \ce\
sets given by a \fin\ set of indices.

\subsection{Kernels and minimal numberings}
\label{sec:kernels}

For positive and decidable numberings and for minimality we follow
Ershov~\cite{Ershov1977} and Badaev and
Goncharov~\cite[Definitions~1.2 and 3.1]{BadaevGoncharov2000}. For positive
and negative numberings over admissible sets see~\cite{KPF2020,KPF2023}.

\begin{definition}\label{kernel}
The \emph{kernel} of $\alpha$, or its \emph{numeration equivalence} in the
terminology of Ershov~\cite[p.~52]{Ershov1977}, is
\[
                         \theta_\alpha=\{(x,y):\alpha(x)=\alpha(y)\}.
\]
We say that $\alpha$ is \emph{positive}, \emph{negative} or
\emph{decidable} according as $\theta_\alpha$ is \ce, co-\ce\ or \comp. A
one-to-one \comp\ numbering is a \emph{Friedberg numbering}. A
\emph{Friedberg degree} is a Rogers degree containing a Friedberg
numbering.

A numbering $\alpha$ of $\A$ is \emph{minimal} if, for every numbering
$\beta$ of $\A$, $\beta\kle\alpha$ implies $\alpha\kle\beta$.
\end{definition}

If $\alpha\in\Com(\A)$ and $\beta$ is a numbering of $\A$ reducible to
$\alpha$, then $\beta\in\Com(\A)$. Thus $\alpha$ is minimal if and only if
$\degof{\alpha}$ is a minimal element of $\R(\A)$.

\begin{definition}\label{ceers}
As in~\cite[Definition~2.1]{ALMS2022}, a \emph{$\kappa$-ceer} is a
\ce\ equivalence relation on $\kappa$. For equivalence relations $E$ and
$F$ on $\kappa$, we write $E\kle F$ if there is a \comp\ function $f$ so
that $x\,E\,y$ if and only if $f(x)\,F\,f(y)$. We write $E\equiv F$ for
mutual reducibility and $\Ceers$ for the partial order of degrees of
$\kappa$-ceers under this reducibility.
\end{definition}

Every reduction of $\alpha$ to $\beta$ also reduces $\theta_\alpha$
to $\theta_\beta$. The converse fails even for Friedberg numberings
(Corollary~\ref{fried}).

The following is the $\kappa$-analogue of
Badaev's criterion~\cite[Theorem~1.1]{Badaev1992Minimal}
(see also~\cite[Theorem~3.5]{BadaevGoncharov2000}).

\begin{proposition}\label{minimality}
A numbering $\alpha$ of $\A$ is minimal if and only if for every \ce\ set
$W$ with $\alpha(W)=\A$ there is a $\kappa$-ceer $E\subseteq\theta_\alpha$
so that every $E$-class meets $W$.
\end{proposition}
\begin{proof}
Suppose $\alpha$ is minimal. Take a \comp\ map $g$ onto $W$. Since
$\alpha\circ g$ is a numbering of $\A$, there is an $f$ reducing $\alpha$
to $\alpha\circ g$. Let $E$ be the equivalence relation generated by all
pairs $(x,g(f(x)))$. Then $E\subseteq\theta_\alpha$, and every $x$ is
$E$-equivalent to an element of $W$. Now $x\,E\,y$ if and only if
there are $n<\omega$ and a sequence $x=x_0,\ldots,x_n=y$ such that for
each $i<n$ either $x_{i+1}=g(f(x_i))$ or $x_i=g(f(x_{i+1}))$. Hence
$E$ is a $\kappa$-ceer.

Conversely, let $\beta=\alpha\circ g$ be a numbering of $\A$, with $g$
\comp. Apply the hypothesis to $W=\ran(g)$. On input $x$, search for a $y$
with $x\,E\,g(y)$. Such a $y$ exists and $\alpha(x)=\beta(y)$.
\end{proof}

\begin{corollary}\label{positive}
Every positive numbering is minimal. If $\alpha$ is a negative
\comp\ numbering of a family of size $\kappa$, then some Friedberg
numbering reduces to $\alpha$. Moreover, such an $\alpha$ is minimal if and
only if it is decidable.
\end{corollary}
\begin{proof}
For the first assertion, take $E=\theta_\alpha$ in
Proposition~\ref{minimality}. For the second, note that the set of least
representatives of the $\theta_\alpha$-classes is \ce{} Indeed, $x$ is
such a representative if and only if $(y,x)\notin\theta_\alpha$ for all
$y<x$. There are $\kappa$ such representatives, so we can list them
without repetition. This gives a Friedberg numbering below $\alpha$. If
$\alpha$ is minimal, it reduces to this numbering and hence is decidable.
The converse follows from the first assertion.
\end{proof}

\section{Upper cones in Rogers semilattices}
\label{sec:cone}

We study the partial orders which can be embedded above a given
non-greatest degree. The corresponding question for computable
numberings is the first part of Question~6 of Badaev and
Goncharov~\cite[p.~30]{BadaevGoncharov2000}.

Fix $\mu,\nu\in\Com(\A)$ with $\mu\nle\nu$. We construct numberings
$\gamma_i$, $i<\kappa$, such that $\mu\nle D_\kappa$ and
$\gamma_i\nle D_{\om i}$ for all $i<\kappa$. Then $D_X\leq D_Y$ if
and only if $X\subseteq Y$, giving the embedding of Theorem~\ref{main}.
Similar arguments appear in Marchenkov~\cite[Lemma~1]{Marchenkov1972}
and Badaev~\cite[Theorem~2]{Badaev1974}.

For the assertion about meets we follow Selivanov~\cite{Selivanov1976}.
Suppose $\mathcal F$ is as in Theorem~\ref{main}(3) and has no least
member. Given a common lower bound of the $\mathbf d_X$, $X\in\mathcal F$,
we construct a common lower bound which is not below the given one.
See also the proof of Theorem~1 of Bereznyuk and
Gailit~\cite{BereznyukGailit1996}.

\begin{lemma}\label{strategy}
Let $\mu,\nu\in\Com(\A)$ with $\mu\nle\nu$. Then there is a uniformly
\comp\ sequence $(\gamma_i)_{i<\kappa}$ of numberings of $\A$ such that,
with the notation of Definition~\ref{sums},
\begin{enumerate}
\item $\mu\nle D_\kappa$,
\item $\gamma_i\nle D_{\om i}$ for each $i<\kappa$, and
\item if $I\subseteq\kappa$ is \fin, $|I|\geq 2$ and $\pi\in\Com(\A)$
satisfies $\pi\leq D_{\om i}$ for every $i\in I$, then there is a
$\sigma\in\Com(\A)$ with $\sigma\leq\gamma_i$ for every $i\in I$ and
$\sigma\nle\pi$.
\end{enumerate}
\end{lemma}

\begin{proof}[Proof of Theorem~\ref{main} from Lemma~\ref{strategy}]
Choose $\mu\in\mathbf b$ and $\nu\in\mathbf a$, and let $\mathbf d_X=\degof{D_X}$.
Clearly $\mathbf d_\varnothing=\mathbf a$, and (1) gives $\mathbf b\nle\mathbf d_\kappa$.
If $i\in X\setminus Y$, then
\[
   \gamma_i\leq D_X\qquad\text{and}\qquad D_Y\leq D_{\om i}.
\]
Thus, by (2), $\mathbf d_X\nle\mathbf d_Y$. Conversely, if $X\subseteq Y$,
then $D_X\leq D_Y$, so $\mathbf d_X\leq\mathbf d_Y$.
If $\mathcal F\subseteq\C$ is nonempty, $\mathcal F\in L$
and $|\mathcal F|<\kappa$, choose in $L$ a \fin\ sequence of indices
for its members. By the observation following Definition~\ref{sums}
and Lemma~\ref{joins},
\[
               \mathbf d_{\bigcup\mathcal F}
               =\bigvee_{X\in\mathcal F}\mathbf d_X.
\]

Now let $\mathcal F\subseteq\C$ be nonempty and of size less than
$\kappa$, but not necessarily in $L$. The degree $\mathbf a$ is a common
lower bound of the $\mathbf d_X$, $X\in\mathcal F$. If $\mathcal F$ has
a least member, its image is the meet. Suppose that $\mathcal F$ has no
least member. Let $\mathbf c$ be any common lower bound and let $\pi$
represent $\mathbf c$.
For each $X\in\mathcal F$ choose
\[
                 i_X\in X\setminus\bigcap\mathcal F.
\]
Such an $i_X$ exists since $X$ is not least. Some $Y\in\mathcal F$
omits $i_X$, so $\pi\leq D_Y\leq D_{\om{i_X}}$.

The set $\{i_X:X\in\mathcal F\}$ need not belong to $L$. By regularity
there is a $\delta<\kappa$ greater than every $i_X$. Let
\[
                 I=\{i<\delta:\pi\leq D_{\om i}\}.
\]
Since the sequence in the lemma is constructed in $L$ and reducibility is
absolute, $I$ belongs to $L$, and hence to $L_\kappa$ by Lemma~\ref{L}(2).
It contains every $i_X$. At least two of these are distinct, as otherwise
their common value would belong to $\bigcap\mathcal F$. Take $\sigma$ as
in (3). For each $X\in\mathcal F$ we have $\sigma\leq\gamma_{i_X}\leq D_X$.
Since $\sigma\nle\pi$, the degree of $\pi\oplus\sigma$ is a common
lower bound strictly above~$\mathbf c$.

Finally suppose that $\mathcal F\in L$ and has no least member. In $L$ take
the least index of each $X\in\mathcal F$. From this index and indices for
$\nu$ and the sum of the $\gamma_i$ we obtain an index for $D_X$ by
Definition~\ref{sums}. Thus $\{\mathbf d_X:X\in\mathcal F\}$ is a
constructible family of degrees. Lemma~\ref{joins}(2) now gives the
cofinality and the continuous cofinal chain. Moreover, membership in
$\bigcap\mathcal F$ is a \fin\ conjunction of uniformly \ce\ conditions,
using the sequence of indices chosen in $L$. Thus $\bigcap\mathcal F$
is \ce\ and the chain can start at $\mathbf d_{\bigcap\mathcal F}$.
In particular, this applies to any two incomparable sets in $\C$.
\end{proof}

\subsection{The strategy for one requirement}

The strategy for each requirement proceeds in rounds $a<\kappa$,
beginning with round $0$. Initialization interrupts the strategy and
causes it to start again at round $0$. A \emph{run} consists of the
successive rounds from such a start until the next initialization,
if any, including any unfinished round.

Consider the requirement that $\varphi_e$ not reduce $\gamma_i$ to
$D_{\om i}$. In round $a$ we choose a fresh index $y_a$ in $\gamma_i$,
begin copying $\mu(a)$ into $\gamma_i(y_a)$ and wait for
$\varphi_e(y_a)$ to converge. If
$\iota_{\kappa\setminus\{i\}}(\varphi_e(y_a))=(*,b_a)$, then
$D_{\om i}(\varphi_e(y_a))=\nu(b_a)$. Otherwise the corresponding pair is
$(j,x)$ for some $j\ne i$, and we need a $b_a$ with
$\gamma_j(x)=\nu(b_a)$. Suppose that the strategy is never again
initialized and that we obtain such a $b_a$ effectively for every $a$.
If $\varphi_e$ were a reduction, then $a\mapsto b_a$ would reduce
$\mu$~to~$\nu$.

Suppose that $\gamma_j(x)$ is copying $\mu(c)$ and that $F$ is the
\fin\ set so far enumerated into $\gamma_j(x)$. Search for a $b$ with
$F\subseteq\nu(b)$. Such a $b$ exists since $\mu(c)$ occurs in $\nu$.
We can now \emph{switch} $\gamma_j(x)$ to $\nu(b)$ by copying all of
$\nu(b)$, including the elements enumerated before the switch.

We cannot switch a set controlled by a higher-priority requirement.
If the higher-priority requirements together use fewer than $\kappa$
indices, we can choose in $L$ a \fin\ function giving a $\nu$-index for
each of the corresponding sets.

To bound the number of indices used by a requirement we repeat in
each round all the comparisons made in earlier rounds of the same run.
Thus in round $a$ we compare the approximations to $\gamma_i(y_c)$ and
$D_{\om i}(\varphi_e(y_c))$ for every $c\leq a$. It may happen that
$\varphi_e$ is total and
\[
                 \gamma_i(y_a)\ne D_{\om i}(\varphi_e(y_a)).
\]
A difference between the two approximations at a single stage does not
suffice to establish this inequality, since approximations to equal sets
may also differ. We use the following fact to show that some round
remains unfinished if the strategy is never initialized again.

\begin{fact}\label{test}
For each $r<\kappa$, let $(A_{r,s})_{s<\kappa}$ be an increasing sequence
of \fin\ sets with union $A_r$. For a \fin\ set $\mathcal P\subseteq\kappa\times\kappa$
and $s\leq t<\kappa$, let $T(\mathcal P,s,t)$ hold if for every $(r,q)\in \mathcal P$,
\[
        A_{r,s}\subseteq A_{q,t}\qquad\text{and}\qquad
        A_{q,s}\subseteq A_{r,t}.
\]
\begin{enumerate}
\item If $A_r=A_q$ for all $(r,q)\in \mathcal P$, then for each $s<\kappa$,
$T(\mathcal P,s,t)$ holds for all sufficiently large $t<\kappa$.
\item Let $(\mathcal P_a)_{a<\kappa}$ be an increasing sequence of \fin\
subsets of $\kappa\times\kappa$. Suppose that $s_a\leq t_a<\kappa$ and $T(\mathcal P_a,s_a,t_a)$
holds for each $a<\kappa$. If the $s_a$ are unbounded in $\kappa$, then
$A_r=A_q$ for every $(r,q)\in\bigcup_{a<\kappa}\mathcal P_a$.
\end{enumerate}
\end{fact}
\begin{proof}
(1) Fix $s$. For each $(r,q)\in \mathcal P$ and each $x\in A_{r,s}$ choose a
stage at which $x$ enters $A_q$. Make the analogous choices for
$x\in A_{q,s}$. By regularity there are fewer than $\kappa$ choices
and their stages have a common bound below $\kappa$. Since the
approximations are increasing, every $t\geq s$ above this bound suffices.

(2) Fix $(r,q)\in \mathcal P_b$ and $x\in A_r$. The $s_a$ with $a\geq b$ are
unbounded by regularity. Choose $a\geq b$ with $x\in A_{r,s_a}$.
Since $(r,q)\in \mathcal P_a$, we have $x\in A_{q,t_a}\subseteq A_q$.
Interchanging $r$ and $q$ gives the reverse inclusion.
\end{proof}

For Lemma~\ref{strategy}(3) we begin copying $\mu(a)$ into
$\sigma(y)$ and into $\gamma_i(u_i)$ for each $i\in I$, where $y$
and the $u_i$ are fresh indices in the respective numberings. The
reduction of $\sigma$ to $\gamma_i$ being constructed maps $y$ to $u_i$.
Suppose that $f$ reduces $\sigma$ to $\pi$ and that $g_i$ reduces $\pi$ to
$D_{\om i}$ for each $i\in I$. Let $z=f(y)$ and let $r_i$ be the
pair corresponding to the index $g_i(z)$ in $D_{\om i}$.

Suppose that all the $r_i$ belong to $\{(j,u_j):j\in I\}$.
If $r_i=(j,u_j)$, then $j\ne i$ and $r_j=(k,u_k)$ for some $k\ne j$.
We switch only $\gamma_j(u_j)$.
Thus $\gamma_k(u_k)$ continues to copy $\mu(a)$ together with
$\sigma(y)$. Since $g_j$ and $g_i$ both preserve the value of $\pi(z)$,
$\gamma_j(u_j)=\pi(z)=\gamma_k(u_k)$, so the switch preserves the
equality $\sigma(y)=\gamma_j(u_j)$.

\subsection{The construction}

\begin{proof}[Proof of Lemma~\ref{strategy}]
The requirements for (1) and (2) are
\[
\begin{aligned}
 P_e &\colon\quad \mu\ne D_\kappa\circ\varphi_e,\\
 Q_{i,e}&\colon\quad \gamma_i\ne D_{\om i}\circ\varphi_e.
\end{aligned}
\]
For (3) consider each pair $\tau=(I,(p_i)_{i\in I})\in L_\kappa$,
where $I\subseteq\kappa$, $|I|\geq 2$ and $p_i<\kappa$. Let $H_{\tau}$ be the
assertion that all the $\varphi_{p_i}$ are total and that the maps
\[
            z\longmapsto D_{\om i}(\varphi_{p_i}(z))\qquad(i\in I)
\]
are identical. If $H_{\tau}$ holds, write $\pi_{\tau}$ for this common
map, which need not be onto $\A$. For each $\tau$ we construct a
numbering $\sigma_{\tau}$ whether or not $H_\tau$ holds. We require
that if $H_{\tau}$ holds, then $\sigma_{\tau}\leq\gamma_i$ for every
$i\in I$. For (3) we also impose the requirements
\[
 R_{\tau,e}\colon\quad H_{\tau}\ \Longrightarrow\
             \sigma_{\tau}\ne\pi_{\tau}\circ\varphi_e .
\]
Given $\pi$ as in (3), we can choose in $L$ one index for each of
the reductions $\pi\leq D_{\om i}$.
The resulting $\tau$ belongs to $L_\kappa$ and gives $\pi_{\tau}=\pi$.

Order the requirements $\kappa$-computably in type $\kappa$. Use as
the code of $\tau$ its least index in the effective enumeration of
$L_\kappa$, checking equality with each preceding term.

In applying Fact~\ref{test} we use a fixed effective coding of pairs
consisting of a symbol for a numbering and an index in that numbering.
Different symbols give different codes even if the numberings are equal.
We use the pairs $(i,x)$ and $(*,x)$ of Definition~\ref{sums} for
$\gamma_i$ and $\nu$, respectively, so that
\[
           A_{(i,x)}=\gamma_i(x), \qquad A_{(*,x)}=\nu(x).
\]
We use distinct additional symbols $\mathsf m$ and $\mathsf s_\tau$ for
$\mu$ and the $\sigma_\tau$, respectively. Thus
$A_{(\mathsf m,x)}=\mu(x)$ and $A_{(\mathsf s_\tau,x)}=\sigma_\tau(x)$.
The pair $\iota_X(m)$ corresponding to an index $m$ of $D_X$ is
independent of the sets enumerated in the columns.

Put $\gamma_i(\operatorname{ev}(x))=\sigma_\tau(\operatorname{ev}(x))=\nu(x)$
for all $i,\tau$ and $x$. We regard $x$ as a permanent $\nu$-index for
both $A_{(*,x)}$ and $A_{(i,\operatorname{ev}(x))}$, for every $i<\kappa$.
Initially all odd indices are unused. By a
fresh index we mean the least unused odd index in the specified
numbering. At the end of stage $s$, in every numbering under construction
with code at most $s$, let the set at each still unused odd index
$x\leq s$ copy $\nu(0)$ permanently. For each such index $x$ in
$\sigma_\tau$ record $\operatorname{ev}(0)$ as its image in each
$\gamma_i$, $i\in I$.

Once an index is used, the corresponding set either has a permanent
$\nu$-index or is controlled by a requirement and copies some $\mu(a)$.
All the sets introduced in round $a$ of a run and still controlled by
that requirement copy the same approximation to $\mu(a)$ at each stage.
Only an $R$-requirement may switch one of these sets separately, and
only in the round in which it was introduced.

\pfpart{Initialization}
When a requirement is initialized, we consider each round $a$ of
its current run separately. All sets introduced in that round and
still controlled by the requirement are switched to the same $\nu(b)$.
Such a $b$ exists since the current approximations to these sets
coincide and are contained in $\mu(a)$. The rounds of this run are
cancelled. When the requirement is next considered it starts a new
run at round $0$. Permanent $\nu$-indices and recorded images of
$\sigma_\tau$-indices remain unchanged.

\pfpart{Stages}
At stage $s$ we consider the requirements of priority at most $s$ in
order. Each continues its unfinished round, if any, and completes at
most one round. While a requirement waits for a computation to converge
or for a condition to hold, we use the current stage approximations
and continue copying. By the end
of stage $s$, for every odd index in use, we enumerate into the
corresponding set the stage-$s$ approximation to the set it is to copy.

For each requirement, $A_{r,s}$ denotes the current approximation to
$A_r$ when the requirement is considered at stage $s$. For $\mu$,
$\nu$ and the even copies of $\nu$ we use the given stage-$s$
approximations. We put $A_{r,s}=\varnothing$ for unused indices and
for all $r$ before the first stage at which the requirement is
considered.

At a limit stage we take unions of the enumerations. A requirement
initialized cofinally often below the limit starts a new run when next
considered. Otherwise we retain its current run, if any, with all records,
pending computations and conditions. If the retained
run has no pending round, begin round $\eta$, where $\eta$ is the
order type of its completed rounds.

\pfpart{Round $a$}
In round $a$ choose $v_a$ and a target $r$ as follows.
\begin{enumerate}
\item For $P_e$ put $v_a=(\mathsf m,a)$. Wait for $\varphi_e(a)$ to
converge and put $r=\iota_\kappa(\varphi_e(a))$.
\item For $Q_{i,e}$ choose a fresh index $y$ in $\gamma_i$ and start
copying $\mu(a)$ into $\gamma_i(y)$. Put $v_a=(i,y)$. Wait for
$\varphi_e(y)$ to converge and put
$r=\iota_{\kappa\setminus\{i\}}(\varphi_e(y))$.
\item For $R_{\tau,e}$ choose a fresh index $y$ in $\sigma_\tau$ and a
fresh index $u_i$ in each $\gamma_i$, $i\in I$. Start copying $\mu(a)$
into $\sigma_\tau(y)$ and all the $\gamma_i(u_i)$. Record $u_i$ as
the image of $y$ in $\gamma_i$. Put $v_a=(\mathsf s_\tau,y)$. Wait
for $z=\varphi_e(y)$ and then for all the $\varphi_{p_i}(z)$ to
converge. For each $i\in I$ put
\[
                 r_i=\iota_{\kappa\setminus\{i\}}(\varphi_{p_i}(z)).
\]

Let $U=\{(j,u_j):j\in I\}$. If $r_i\notin U$ for some $i\in I$,
let $r=r_i$ for the least such $i$. Otherwise let $i=\min I$ and
write $r_i=(j,u_j)$. Since $D_{\om i}$ omits column $i$, we have
$j\ne i$. Switch $\gamma_j(u_j)$ permanently to some $\nu(b)$ and put
$r=r_i$. We have $r_j=(k,u_k)$ for some $k\ne j$, so $\gamma_k(u_k)$
and $\sigma_\tau(y)$ continue copying $\mu(a)$ together.
\end{enumerate}

\pfpart{Action for the target $r$}
If $r$ corresponds to an unused index, let $A_r$ copy $\nu(0)$
permanently. If $A_r$ already has a permanent $\nu$-index or is
controlled by a higher-priority requirement, do nothing. If a
lower-priority requirement controls $A_r$, initialize that requirement.
This gives $A_r$ a permanent $\nu$-index.

The only remaining case is that the requirement under consideration
still controls $A_r$. This is impossible for $P_e$, which controls no
sets, and for $Q_{i,e}$, which controls sets only in the omitted
column $\gamma_i$. For $R_{\tau,e}$, if $r\in U$ we have already
switched $A_r$. Thus $A_r$ was introduced in an earlier round $c<a$
of the same run. Record $c$ and let $A_r$ continue copying $\mu(c)$.

For $P$ and $Q$ record the pair $(v_a,r)$. For $R$ record $(v_a,r_i)$
for every $i\in I$, including the pair for the set switched in this
round, if any. The codes in a recorded pair remain unchanged even
if one of the sets is subsequently switched. Let $\mathcal P_a$
consist of all pairs recorded in this run through round $a$. At the
stage $s_a$ at which we record the pairs for round $a$, save $A_{q,s_a}$
for each $q$ occurring in $\mathcal P_a$. Complete the round at the
first subsequent stage $t_a$ at which $T(\mathcal P_a,s_a,t_a)$ holds.
This is a bounded condition on the saved and current approximations.

\par\smallskip\noindent\emph{Verification.}\par\nobreak

\par\smallskip\noindent\emph{Claim (a). The $\gamma_i$ and $\sigma_{\tau}$
are uniformly \comp\ numberings of $\A$.}\par\nobreak
At a switch the common approximation to the sets being switched is
a \fin\ subset of $\mu(a)$, and $\mu(a)=\nu(b)$ for some $b$.
Hence the search for a $\nu$-index terminates. Each requirement uses
fewer than $\kappa$ new indices and compares fewer than $\kappa$
pairs at any one stage. By regularity,
each stage of the construction is \fin. Hence the sets $\gamma_i(x)$
and $\sigma_\tau(x)$ are uniformly \ce{}
Every odd index is eventually used. The corresponding set either copies
some $\mu(a)$ from some stage on or is assigned a permanent $\nu$-index
$b$ such that $\nu(b)$ contains all elements enumerated so far.
Thus all sets belong to $\A$, and the even indices ensure surjectivity.

\par\smallskip\noindent\emph{Claim (b). If $H_{\tau}$ holds, then
$\sigma_{\tau}\leq\gamma_i$ for every $i\in I$.}\par\nobreak
Fix $\tau=(I,(p_i)_{i\in I})$ and $\ell\in I$. We define a \comp\
map from $\sigma_{\tau}$-indices to $\gamma_\ell$-indices. On even
indices use the identity, since
$\sigma_\tau(\operatorname{ev}(x))=\nu(x)=\gamma_\ell(\operatorname{ev}(x))$.
For an odd index $y$, wait until it is used
and take its recorded image. If $\sigma_\tau(y)$ was assigned to
$\nu(0)$ at the end of a stage, its image is $\operatorname{ev}(0)$.
Otherwise the recorded image is $u_\ell$. If $\gamma_\ell(u_\ell)$
was never switched separately, then $\sigma_\tau(y)=\gamma_\ell(u_\ell)$
even if the requirement was later initialized. In the remaining case
$\ell=j$, where $i=\min I$, $r_i=(j,u_j)$ and $r_j=(k,u_k)$. We still
have $\gamma_k(u_k)=\sigma_\tau(y)$. By $H_\tau$, for the argument $z$
at which the switch was made,
\[
       \gamma_j(u_j)=D_{\om i}(\varphi_{p_i}(z))
       =D_{\om j}(\varphi_{p_j}(z))=\gamma_k(u_k)=\sigma_{\tau}(y).
\]
Thus the recorded image in $\gamma_j$ is also correct.

\par\smallskip\noindent\emph{Claim (c). Each requirement uses fewer than
$\kappa$ fresh indices, completes fewer than $\kappa$ rounds, chooses
fewer than $\kappa$ targets and is initialized fewer than $\kappa$
times.}\par\nobreak
We argue by induction on priority. By regularity and the induction
hypothesis there is a stage $\rho$ after which no higher-priority
requirement uses a fresh index, chooses a target or is initialized.
Thus the given requirement is never initialized after $\rho$ and has
been considered fewer than $\kappa$ times by that stage. Consider its
final run, including any rounds of this run before $\rho$.

Suppose the run completes $\kappa$ rounds. Since
$s_a<t_a\leq s_{a+1}$ for every $a<\kappa$, the recording stages $s_a$
are unbounded in $\kappa$. We have $A_{v_a}=\mu(a)$, since we never
switch $A_{v_a}$ in this run. If $r$ is the target chosen in round $a$,
then $(v_a,r)\in\mathcal P_a$. Hence $A_r=\mu(a)$ by Fact~\ref{test}(2).
These equalities yield a reduction of $\mu$ to $\nu$ as follows.

Let $F$ be the set of targets $r$ chosen in this run for which a
higher-priority requirement controlled $A_r$ at the time of the choice.
Through stage $\rho$ there were fewer than $\kappa$ choices. After $\rho$
the higher-priority requirements control fewer than $\kappa$ sets and
choose no fresh indices. Thus $|F|<\kappa$. Since the construction takes
place in $L$, we have
$F\in L$. Choose in $L$ a function $q$ on $F$ such that
$\nu(q(r))=A_r$ for every $r\in F$. By Lemma~\ref{L}, $q\in L_\kappa$.

With $q$ and the beginning of the run as parameters, simulate the
construction through the action on the target $r$ in round $a$. If
$A_r$ now has a permanent $\nu$-index, take this index
as $h(a)$. If a higher-priority requirement controls $A_r$, put
$h(a)=q(r)$. Otherwise $A_r$ was introduced in round $c<a$ of this
run. Since the run is never interrupted and $A_r$ can no longer be
switched separately, $A_r=\mu(c)$. Thus $\mu(a)=\mu(c)$ and we put
$h(a)=h(c)$.
Each such step strictly decreases the round number, so after finitely
many steps we obtain a permanent $\nu$-index or a value of $q$. Thus
$h$ is a total \comp\ function with $\mu(a)=\nu(h(a))$ for every $a$,
a contradiction.

The final run therefore completes fewer than $\kappa$ rounds. The earlier
runs together take fewer than $\kappa$ stages. Each round, finished or
not, uses fewer than $\kappa$ fresh indices and chooses at most one
target. The claim follows by regularity.

\par\smallskip\noindent\emph{Claim (d). Every requirement is
met.}\par\nobreak
If $P_e$ or $Q_{i,e}$ fails, then $\varphi_e$ is total and
$A_{v_a}=A_r$ for each pair recorded in the final run, since the
reduction holds for the sets finally enumerated. If $R_{\tau,e}$
fails, then $H_\tau$ holds and $\sigma_\tau=\pi_\tau\circ\varphi_e$.
Hence $A_{r_i}=\pi_\tau(z)=\sigma_\tau(y)$ for each $i\in I$, even
if one of the sets was switched separately. In either case all the
computations required in each round of the final run converge. By
Fact~\ref{test}(1), $T(\mathcal P_a,s_a,t)$ holds for all sufficiently
large $t$, so round $a$ is completed. If $a<\kappa$ is a limit
ordinal, the stages at which the earlier rounds are completed are
bounded below $\kappa$ by regularity. Thus the final run completes
$\kappa$ rounds, contrary to (c).
\end{proof}

\subsection{Well-ordered chains}

Let $\mathcal F$ be a computable family of c.e.\ sets. By a theorem
of Khutoretskii, every non-greatest degree in $\mathcal R_\omega(\mathcal F)$
is the least element of a chain of order type $\omega_1^{\mathrm{CK}}$.
For this formulation see Ershov~\cite[Chapter~1, \S\,5, Corollary~3 to
Proposition~1, p.~78]{Ershov1977} and Faizrahmanov~\cite[Section~1]{Faizrahmanov2023SMJ}.

For $n\geq 2$, consider $\Sigma^0_n$-computable numberings of families
of $\Sigma^0_n$ sets. Here the universal set of a numbering is
$\Sigma^0_n$ and the reductions are computable functions.
Faizrahmanov~\cite[Corollaries~1 and~2]{Faizrahmanov2023} proved the
same assertion for families admitting a principal numbering and for
finite families. The case of infinite families without a principal
numbering was left open in~\cite[Question~1]{Faizrahmanov2023}.
Faizrahmanov subsequently settled this case in~\cite[Theorem~1]{Faizrahmanov2023SMJ}.
Thus the assertion holds for every $\Sigma^0_n$-computable
family~\cite[Corollary~1]{Faizrahmanov2023SMJ}.

We give a version of Khutoretskii's theorem for \comp\ families.
Let $\theta_\kappa$ denote the supremum of the order types of the
\comp\ well-orderings of $\kappa$. Then
$\omega_1^{\mathrm{CK}}<\kappa<\theta_\kappa$. Indeed, by placing $0$
last and ordering the other ordinals as usual, we obtain a \comp\
well-ordering of $\kappa$ of order type $\kappa+1$.

\begin{corollary}\label{chain}
Let $\mathbf a,\mathbf b\in\R(\A)$ with $\mathbf b\nle\mathbf a$.
There is a strictly increasing chain $(\mathbf c_\xi)_{\xi<\theta_\kappa}$
starting at $\mathbf a$ and bounded above by a degree $\mathbf d$ with
$\mathbf b\nle\mathbf d$. Its first $\kappa$ terms form a continuous chain.
\end{corollary}
\begin{proof}
There are only $\kappa$ many \comp\ binary relations on $\kappa$.
In $L$ list the \comp\ well-orderings of $\kappa$, not necessarily
uniformly, as $(\prec_i)_{i<\kappa}$, with $\prec_0$ the usual ordering.
For $i,x<\kappa$ put
\[
 X_{i,x}=\{\pair{j,y}:j<i,\ y<\kappa\}\cup\{\pair{i,y}:y\prec_i x\}.
\]
Each $X_{i,x}$ is \comp, using $i$ and $x$ as parameters and an index
for $\prec_i$. For fixed $i$ we have
$X_{i,x}\subsetneq X_{i,y}$ if and only if $x\prec_i y$, and
$X_{i,x}\subsetneq X_{j,y}$ whenever $i<j$. Indeed, in the latter case
$\pair{i,x}\in X_{j,y}\setminus X_{i,x}$. These sets form a well-ordered
chain starting with $X_{0,0}=\varnothing$. Its order type is at least
$\theta_\kappa$, since for each $i$ the sets $X_{i,x}$, $x<\kappa$,
form a subchain isomorphic to $(\kappa,\prec_i)$.

Apply Theorem~\ref{main} and take the first $\theta_\kappa$ terms of
the image of this chain. By (1), $\mathbf d=\mathbf d_\kappa$ is the
required upper bound. For every nonzero limit $\lambda<\kappa$ the
sequence $(X_{0,x})_{x<\lambda}$ belongs to $L$ and has union
$X_{0,\lambda}$. Thus (2) gives continuity.
\end{proof}

Given any non-greatest degree $\mathbf a$, choose $\mathbf b\nle\mathbf a$.
By Corollary~\ref{chain}, $\mathbf a$ is the least element of a chain of
order type $\theta_\kappa$ with a non-greatest upper bound.

For $n\geq 2$ and an infinite $\Sigma^0_n$-computable family,
Faizrahmanov~\cite[Theorem~1]{Faizrahmanov2023} shows that a chain
of order type $\omega_1^{\mathrm{CK}}$ starts at every minimal degree.
Moreover, the Rogers semilattice of every $\Sigma^0_n$-computable family
with at least two members contains such a chain~\cite[Corollary~3]{Faizrahmanov2023}.
Both assertions fail for \comp\ families, just as they do for computable
families of c.e.\ sets. For example, let
$\A=\{\{x\}:x<\kappa\}$. Every $\alpha\in\Com(\A)$ is equivalent to
$x\mapsto\{x\}$. Indeed, given $m$, wait for the unique element of
$\alpha(m)$ to be enumerated. Conversely, given $x$, search for an $m$
with $x\in\alpha(m)$. Thus $\R(\A)$ has just one element.
The same argument applies with $\omega$ in place of $\kappa$.

\subsection{Families with two comparable members}

The next theorem gives two sufficient conditions for $\A$ to have
inequivalent \comp\ numberings. We follow the formulation of Badaev's
result in Badaev and Goncharov~\cite[Theorem~2.14]{BadaevGoncharov2000}.
See also the theorem and Corollary~2 in~\cite{Badaev1993Cardinality}.
We use the notation of Definition~\ref{separation}.

\begin{theorem}\label{sep}
Suppose $A,B\in\A$ and $A\subsetneq B$. Each of the following implies that
$\R(\A)$ has $\kappa$ elements and is not a lattice.
\begin{enumerate}
\item For some $\nu\in\Com(\A)$, the index set $\nu^{-1}(\{A\})$ is
effectively separable from $\nu^{-1}(\{B\})$.
\item The set $\kappa\setminus B$ is effectively separable from $A$.
\end{enumerate}
In case (1) there is an interval with least element $\degof{\nu}$
isomorphic to $\mathbf M_\kappa$.
\end{theorem}
\begin{proof}
Suppose first that (1) holds, as witnessed by $\nu$ and $S$. For $X\in\C$
define $\nu_X$ by $\nu_X(0,x)=\nu(x)$ and
\[
      \nu_X(1,x)=
      \begin{cases}
      A & \text{if }x\notin X,\\
      B & \text{if }x\in X.
      \end{cases}
\]
Since $A\subseteq B$, we can enumerate $A$ into $\nu_X(1,x)$ and
also enumerate $B$ if $x$ enters $X$. Thus $\nu_X$ is \comp. For
nonempty proper $X,Y\in\C$ we claim that
\[
                      \nu_X\leq\nu_Y\quad\Longleftrightarrow\quad X\leq_m Y.
\]
If $h$ many-one reduces $X$ to $Y$, then the map
$(0,x)\mapsto(0,x)$, $(1,x)\mapsto(1,h(x))$ reduces $\nu_X$ to
$\nu_Y$. Conversely, let $u$ reduce $\nu_X$ to $\nu_Y$ and fix
$b\in B\setminus A$. Given $x$, if $u(1,x)=(1,y)$, output $y$.
If $u(1,x)=(0,y)$, then $\nu(y)$ is either $A$ or $B$. Wait for
$y$ to enter $S$ or for $b$ to enter $\nu(y)$. Exactly one of these
events occurs. In the first case output a fixed element of
$\kappa\setminus Y$ and in the second a fixed element of $Y$.

By the $m$-completeness of $K$, the range of the embedding is contained
in $[\degof{\nu},\degof{\nu_K}]$. To see that its range is the whole
interval, fix
$\nu\leq\eta\leq\nu_K$, and let $f$ witness the latter reduction. Put
\[
               X=\{x:(\exists y\in K)\ f(x)=(1,y)\}.
\]
Then $X$ is \ce{} To reduce $\eta$ to $\nu_X$, put
\[
 g(x)=
 \begin{cases}
 (0,y)&\text{if } f(x)=(0,y),\\
 (1,x)&\text{if } f(x)=(1,y).
 \end{cases}
\]
In the second case $x\in X$ if and only if $y\in K$. Thus in both cases
$\nu_X(g(x))=\nu_K(f(x))=\eta(x)$. Conversely, let $h$ reduce $\nu$ to
$\eta$, and fix $a$ with $\eta(a)=A$. Send $(0,x)$ to $h(x)$. Send
$(1,x)$ to $x$ if $f(x)=(1,y)$ for some $y$, and to $a$ otherwise.
In the latter case $x\notin X$, so $\nu_X(1,x)=A$. Thus $\eta\equiv\nu_X$.
If $X=\varnothing$ or $X=\kappa$ we obtain $\degof{\nu}$, already
represented by $\nu_Y$ for any nonempty proper \comp\ $Y$. Since $K$ is not
\comp, the interval is nontrivial.

Now suppose (2) holds, as witnessed by $S$. We first obtain a \comp\
set $U$ with $A\subseteq U\subseteq B$. For each $x$ let $s$ be the
first stage with $x\in B_s\cup S_s$, and put $x\in U$ if and only if
$x\notin S_s$. Such a stage exists since $B\cup S=\kappa$. The
inclusions follow from $A\cap S=\varnothing$ and the choice of $s$.

Fix $\xi\in\Com(\A)$. We construct $\mu,\nu\in\Com(\A)$ with
$\mu\nle\nu$. Put $\mu(\operatorname{ev}(x))=\xi(x)$. Each
$\mu(\operatorname{od}(x))$ initially copies $A$ and may be switched
once to $B$. The requirement $C_a$ ensures that $\xi(a)$ has a
$\nu$-index, and $P_e$ ensures that $\varphi_e$ does not reduce
$\mu$ to $\nu$. Order these requirements effectively in type $\kappa$.
At stage $s$ consider the first $s+1$ requirements in order.

If $C_a$ has no index, choose the least unused index $y$ in $\nu$
and let $\nu(y)$ copy $\xi(a)$ until this index is cancelled. For
unused $y$ the current approximation to $\nu(y)$ is empty. At the end
of stage $s$ put $\nu(y)=B$ permanently for each still unused $y<s$.

If $P_e$ has not stopped and has no computation pending, choose the least
odd $\mu$-index $x$ that no requirement $P_j$ has previously chosen.
Let $\mu(x)$ continue copying $A$ while waiting for $\varphi_e(x)$ to converge.
If $\varphi_e(x)=y$, proceed as follows.
\begin{enumerate}
\item If $\varphi_e(x')=y$ for some $x'$ previously chosen by $P_e$,
put $\mu(x)=B$, keep $\mu(x')=A$ and stop.
\item Otherwise, if $y$ is the current index of some $C_a$ of higher
priority, record $y$ and keep $\mu(x)=A$ permanently. Choose a fresh
odd index when $P_e$ is next considered.
\item Otherwise, if the current approximation to $\nu(y)$ is
contained in $U$, put $\nu(y)=B$ permanently and cancel the assignment
of $y$ to $C_a$ if there is one. If $\nu(y)$ already contains an
element outside $U$, do nothing to $\nu(y)$. In either case keep
$\mu(x)=A$ and stop.
\end{enumerate}
At limit stages we take unions of the enumerations and retain the
recorded values, the pending computations and all assignments that have
not been cancelled. A requirement
$P_e$ which has stopped never acts again.
$P_e$ chooses another index only in case (2). Thus in case (1)
we have $\mu(x)\ne\mu(x')$ but $\varphi_e(x)=\varphi_e(x')$. In
case (3) the assignment $\nu(y)=B$ is possible since $U\subseteq B$.
If $\nu(y)$ contains an element outside $U$, then $\nu(y)\ne A$
since $A\subseteq U$.

Each $P_e$ cancels at most one index, always that of a lower-priority
requirement. Since fewer than $\kappa$ requirements can cancel an
index of $C_a$, by regularity $C_a$ eventually has a permanent index.
Thus $\nu$ is onto $\A$. Again by regularity, the requirements $C_a$
of higher priority than a given $P_e$ use fewer than $\kappa$ indices
over the entire construction.
If case (2) occurred $\kappa$ times for $P_e$, then $\varphi_e$
would take $\kappa$ distinct values among these indices. Thus, if
$\varphi_e$ is total, $P_e$ eventually stops in case (1) or (3).
Hence $\mu\nle\nu$. In both cases of the theorem the conclusion
now follows from Corollary~\ref{global}.
\end{proof}

For instance, if $\A$ has a positive \comp\ numbering $\nu$, then for any
$A\subsetneq B$ in $\A$ the index set $\nu^{-1}(\{A\})$ itself witnesses
(1).

\subsection{The cofinality of common lower bounds}

The assumption $\mathcal F\in L$ in Theorem~\ref{main}(4) cannot
in general be omitted, even for countable $\mathcal F$.

\begin{example}\label{ex:cut}
Suppose there is a nonconstructible real $r\in(0,1)$. Then there is
a countable $\mathcal F\subseteq\C$ such that, for the embedding constructed
in the proof of Theorem~\ref{main}, the degrees $\mathbf d_X$, $X\in\mathcal F$, have
no meet and the set of their common lower bounds has cofinality $\omega$.
\end{example}
\begin{proof}
Fix an effective enumeration $(q_n)_{n<\omega}$ of the rationals in
$(0,1)$. For each such rational $q$ let $X_q=\{n<\omega:q_n<q\}$.
Put $\mathcal F=\{X_q:q>r\}$. Every $\mathbf d_{X_t}$ with $t<r$
is a common lower bound of the $\mathbf d_X$, $X\in\mathcal F$.
We claim that the $\mathbf d_{X_t}$ with $t<r$ are cofinal
among the common lower bounds.

Indeed, given any common lower bound $\mathbf c$, consider
\[
          S_{\mathbf c}=\{q\in\mathbb Q\cap(0,1):\mathbf c\leq\mathbf d_{X_q}\}.
\]
This set belongs to $L$, since $\mathbf c$ has a representative given by an
ordinal index, the embedding belongs to $L$ and reducibility is absolute.
Thus $\inf S_{\mathbf c}$ is a constructible real. It is at most $r$ and so
must be strictly below $r$. It follows that $\mathbf c\leq\mathbf d_{X_t}$
for some rational $t<r$. This gives a countable cofinal chain with no last
element, proving both assertions.
\end{proof}

\subsection{A first-order distinction}
\label{sec:elementary}

Write $\mathbf M_\omega$
for the $m$-degrees of nonempty proper c.e.\ sets. We identify $\mathcal R_\omega(\{\varnothing,\{0\}\})$
with $\mathbf M_\omega$ by taking the degree of $\alpha$ to the $m$-degree
of $\{i:\alpha(i)=\{0\}\}$. Every nonempty proper c.e.\ set occurs in this
way, and the same functions witness both reducibilities.

\begin{lemma}\label{omegacut}
There are $\mathbf b,\mathbf c$ in $\mathbf M_\omega$ whose common lower
bounds form a chain of order type $\omega$. Moreover, there is a
uniformly c.e.\ sequence $(A_n)_{n<\omega}$ such that the $n$th
element of this chain is the $m$-degree of $A_n$. This chain has
no join in $\mathbf M_\omega$.
\end{lemma}
\begin{proof}
Consider Ershov's semilattice $D_*$~\cite[Example~2]{Ershov2006}. It
consists of a chain $a_0<a_1<\cdots$, two incomparable elements $b,c$ above
the chain and a greatest element $t=b\vee c$. We apply Ershov's extension
theorem as in the proof of his Corollary~8.

Let $\nu$ enumerate $D_*$ in the order $a_0,t,b,c,a_1,a_2,\ldots$. Give
$D_n=\{0,\ldots,n+3\}$ the order induced by $\nu$. The lattice $\nu[D_n]$
is obtained by identifying the top of the chain $a_0<\cdots<a_n$ with the
bottom of the four-element Boolean algebra $\{a_n,b,c,t\}$, so it is
distributive. The orders on the $D_n$ are uniformly computable, with least
element $0$ and greatest element $1$. The inclusions preserve joins,
although the meet of $b$ and $c$ in $\nu[D_n]$ is $a_n$. Thus we have a
Lachlan $\omega$-spectrum, and $(D_*,\nu)$ is an $L$-semilattice in the
sense of~\cite[pp.~33--34]{Ershov2006}.

Take $P=\{0<1\}$. A $P$-sequence is then a pair $(U,V)$ of c.e.\ sets with
$V\subseteq U$. It represents $V$ on the domain $U$. The total
$P$-sequences are the pairs $(\omega,V)$ with $\varnothing\ne V\ne\omega$.
A reduction between two such pairs must be defined on all of $\omega$ and
is just a many-one reduction between their second components. Thus
$R(P)=\mathbf M_\omega$, and Ershov's $e_*$ is the least degree.

The map $a_0\mapsto e_*$ embeds the computable ideal $\{a_0\}$ onto the
proper ideal $\{e_*\}$. It is effective since we can use a fixed index for
$e_*$. We have $d>a_0$ for every $d\in D_*\setminus\{a_0\}$.
By~\cite[Theorem~3]{Ershov2006} the map extends to an effective
embedding $\lambda$ of $D_*$ onto a proper ideal of $\mathbf M_\omega$.
Thus for some computable $f$,
\[
                 \lambda(\nu(i))=\pi_P(f(i))\qquad(i<\omega),
\]
where $\pi_P$ is the numbering of $\mathbf M_\omega$
in~\cite[Remark~7]{Ershov2006}.

We check that a $\pi_P$-index gives a c.e.\ representative uniformly. Write
$W_e^\omega$ for the $e$th c.e.\ subset of $\omega$ and $K_\omega$ for the
halting set. Since $K_\omega$ is $m$-complete, we may take
$(\omega,K_\omega)$ for the complete $P$-sequence in the definition of
$\pi_P$. To obtain $\pi_P(e)$, restrict this sequence to $W_e^\omega$ and
adjoin a representative of the least degree. Thus we take
$W_e^\omega\cap K_\omega$ on the domain $W_e^\omega$ and add two
new points $u,v$, where $u$ belongs to the set and $v$ does not.
As in~\cite[p.~27]{Ershov2006}, take the inverse image under
a computable surjection onto this enlarged domain. Send $0,1$ to $u,v$,
respectively, and $2+\pair{x,s}$ to $x$ if $x\in W_{e,s}^\omega$ and to $v$
otherwise, using a computable pairing on $\omega$. This gives the uniformly
c.e.\ representatives
\[
           X_e=\{0\}\cup\{2+\pair{x,s}:x\in W_{e,s}^\omega\cap K_\omega\}.
\]
The surjection reduces $(\omega,X_e)$ to the enlarged $P$-sequence.
For the reverse reduction, search for the least preimage of the given
point. This partial computable function is defined on the whole enlarged
domain. Also, $0\in X_e$ and $1\notin X_e$ even if $W_e^\omega=\varnothing$.
Thus $A_n=X_{f(i)}$ represents $\mathbf a_n=\lambda(a_n)$, where
$i=0$ if $n=0$ and $i=n+3$ otherwise.

Put $\mathbf b=\lambda(b)$ and $\mathbf c=\lambda(c)$. Since the range of
$\lambda$ is an ideal, every common lower bound belongs to it. Thus the
common lower bounds are precisely the $\mathbf a_n$. Their join, if it
existed, would be the greatest of these common lower bounds.
\end{proof}

Each $\mathbf a_{n+1}$ is a strong minimal cover of $\mathbf a_n$, i.e.,
$[\mathbf a_0,\mathbf a_{n+1})=[\mathbf a_0,\mathbf a_n]$. Both $\mathbf b$
and $\mathbf c$ are strong minimal covers of the ideal $\{\mathbf a_n:n<\omega\}$.
For the construction of strong minimal covers see Ershov and
Lavrov~\cite[Theorem~1 and Corollary~3]{ErshovLavrov1973}.
Nies~\cite[Lemma~3.1.2]{Nies1998} notes that their construction is
uniform. We use the uniformity of the representatives only
in the remark following the proof of Theorem~\ref{elementary}.

\begin{proof}[Proof of Theorem~\ref{elementary}]
For elements $a,b,c$ of a partial order, put
\[
                 J(a,b,c)=\{x:a\leq x,\ x\leq b,\ x\leq c\}.
\]
Let $\sigma$ be a first-order sentence expressing that there are
$a,b,c$ with $a\leq b$ and $a\leq c$ such that $J(a,b,c)$ is
linearly ordered, has no greatest member and each of its members
other than $a$ has an immediate predecessor in $J(a,b,c)$. Writing
$J(x)$ for the three displayed inequalities, the last clause is
\[
 \forall x\,\bigl((J(x)\land a<x)\ \longrightarrow\
   \exists y\,(J(y)\land y<x\land
     \forall z\,((J(z)\land z<x)\longrightarrow z\leq y))\bigr).
\]

By Lemma~\ref{omegacut}, $\sigma$ holds in $\mathbf M_\omega$. In fact, it
holds in any partial order with a closed interval isomorphic to $\mathbf M_\omega$.
Take $a$ to be the bottom of the interval and $b,c$ the images of the two
degrees in the lemma. Every element of $J(a,b,c)$ belongs to the interval.

For $\mathcal C_\omega$, take a computable Friedberg numbering $\nu$ by
Friedberg's theorem~\cite[Theorem~3]{Friedberg1958}. The construction
in the proof of Theorem~\ref{sep}(1) also applies to computable
numberings of families of c.e.\ sets. Take $A=\varnothing$, $B=\{0\}$
and let $S$ be the singleton consisting of the unique $\nu$-index
of $\varnothing$. For a c.e.\ set $X$, put $\nu_X(0,x)=\nu(x)$ and
let $\nu_X(1,x)$ be $B$ if $x\in X$ and $A$ otherwise. For nonempty
proper c.e.\ sets $X$ the resulting degrees are ordered by $\leq_m$.
If $\nu\leq\eta\leq\nu_{K_\omega}$, fix a reduction $f$ of $\eta$ to
$\nu_{K_\omega}$. The set $X=\{x:(\exists y\in K_\omega)\ f(x)=(1,y)\}$
is c.e. As in Theorem~\ref{sep}(1), $\eta\equiv\nu_X$, and if
$X=\varnothing$ or $X=\omega$, then $\nu_X\equiv\nu$. Thus we have
the required interval.

Conversely, suppose $a,b,c$ witness $\sigma$ in $\R(\A)$. The pair
$\{b,c\}$ belongs to $L$ by Lemma~\ref{L}. If $b,c$ had a greatest
common lower bound, it would be the greatest member of $J(a,b,c)$,
contrary to $\sigma$. By Lemma~\ref{joins}(2) there is a continuous
strictly increasing chain $(\mathbf c_\xi)_{\xi<\kappa}$ of
common lower bounds starting at $a$. All its terms lie in $J(a,b,c)$. Since
$\omega<\kappa$, we have
\[
                 \mathbf c_\omega=\bigvee_{n<\omega}\mathbf c_n .
\]
By linearity, an immediate predecessor of $\mathbf c_\omega$ in $J(a,b,c)$
would bound every $\mathbf c_n$ for $n<\omega$. This is impossible
since $\mathbf c_\omega$ is their least upper bound.
\end{proof}

Lemma~\ref{omegacut} also gives a uniformly computable sequence of
numberings of $\{\varnothing,\{0\}\}$ whose degrees have no join.
On the other hand, every nonempty countable
$\mathcal F\subseteq\R(\A)$ with $\mathcal F\in L$ has a join. Indeed, by
Lemma~\ref{L}(2) its size in $L$ is less than $\kappa$, so we can apply
Lemma~\ref{joins}(1) to a \fin\ sequence of indices for numberings
representing the members of $\mathcal F$.

\section{Small families and principal numberings}
\label{sec:small}

For families of size less than $\kappa$, an isomorphism in $L$ of the
inclusion orderings induces an isomorphism of the Rogers semilattices.
Two families of cardinality $\kappa$ can have isomorphic inclusion
orderings even though only one has a principal numbering.

Until Proposition~\ref{union}, let $|\A|<\kappa$. In $L$, enumerate the
members of $\A$ without repetitions as $(A_p)_{p\in \mathbb P}$, where
$\mathbb P$ is an ordinal less than $\kappa$. We also write $\mathbb P$ for
the partial order on these indices given by
\[
                     p\preceq q\quad\Longleftrightarrow\quad A_p\subseteq A_q .
\]
We can take both $\preceq$ and a sequence $(e_p)_{p\in\mathbb P}$
with $W_{e_p}=A_p$ as parameters in $L_\kappa$. The sets $A_p$ may be
unbounded in $\kappa$.

\begin{lemma}\label{labels}
Let $b:\kappa\longrightarrow \mathbb P$ be onto. Then $m\mapsto A_{b(m)}$
is a \comp\ numbering if and only if
\[
                         U_b=\{(m,p):p\preceq b(m)\}
\]
is \ce{} In particular, an isomorphism in $L$ of the inclusion orderings of
two such families induces an isomorphism of their Rogers semilattices.
\end{lemma}
\begin{proof}
For each $p\in \mathbb P$, we can choose a \fin\ set $G_p\subseteq A_p$ so
that, for every $q\in \mathbb P$,
\[
                         G_p\subseteq A_q\quad\Longleftrightarrow\quad p\preceq q.
\]
Let $G_p$ consist of the least elements of the sets $A_p\setminus A_q$
with $p\npreceq q$. The sequence $(G_p)_{p\in\mathbb P}$ belongs to $L$
and is \fin\ by Lemma~\ref{L}. Since $(m,p)\in U_b$ if and only if
$G_p\subseteq A_{b(m)}$, it follows that $U_b$ is \ce\ whenever
$m\mapsto A_{b(m)}$ is \comp. Conversely, suppose that $U_b$ is \ce{}
For each $m<\kappa$ we have
\[
                  A_{b(m)}=\bigcup_{p\,:\,(m,p)\in U_b} A_p .
\]
Indeed, each set in the union is contained in $A_{b(m)}$, and equality
holds for $p=b(m)$. Thus the sets $A_{b(m)}$ are uniformly \ce{}

Finally, let $h$ be an isomorphism in $L$ of the two inclusion orderings.
In $L$ enumerate the second family without repetitions as $(B_q)_{q<\delta}$,
where $\delta<\kappa$. Define $\widehat h(p)=q$ if $h(A_p)=B_q$.
Then $\widehat h$ is a bijection in $L$ from $\mathbb P$ onto $\delta$,
so $\widehat h\in L_\kappa$ by Lemma~\ref{L}(2). Using the inclusion
ordering of the $B_q$'s to define $U_{\widehat h\circ b}$, we have
\[
 (m,q)\in U_{\widehat h\circ b}
 \quad\Longleftrightarrow\quad (m,\widehat h^{-1}(q))\in U_b .
\]
Thus $m\mapsto A_{b(m)}$ is \comp\ if and only if
$m\mapsto B_{\widehat h(b(m))}$ is \comp. The same functions witness
reducibility between the corresponding numberings of the two families.
\end{proof}

\begin{proposition}\label{bottom}
The semilattice $\R(\A)$ has a least element. If $\mathbb P$ is an
antichain, then $\R(\A)$ has only one element. Otherwise, it contains a
principal ideal isomorphic to $\mathbf M_\kappa$.
\end{proposition}
\begin{proof}
Take a \comp\ surjection $d:\kappa\longrightarrow \mathbb P$, and let
$\delta(m)=A_{d(m)}$. Given any $\alpha\in\Com(\A)$, fix a \fin\
sequence $(a_p)_{p\in\mathbb P}$ with $\alpha(a_p)=A_p$. Then
$m\mapsto a_{d(m)}$ reduces $\delta$ to $\alpha$.
Suppose $\mathbb P$ is an antichain and write $\alpha(m)=A_{b(m)}$.
Then $U_b$ is the graph of $b$, so $b$ is \comp\ by Lemma~\ref{labels}.
To reduce $\alpha$ to $\delta$, given $m$ find an $n$ with $d(n)=b(m)$.

If $\mathbb P$ is not an antichain, fix $p\prec q$. The index set $\delta^{-1}(\{A_p\})$ is
\comp\ and is disjoint from $\delta^{-1}(\{A_q\})$. The interval given by
Theorem~\ref{sep}(1) is a principal ideal since its least element is
$\degof{\delta}$. It is nontrivial since a nonempty proper \comp\ set and
$K$ have different $m$-degrees.
\end{proof}

For $\A=\{A,B\}$ with $A\subsetneq B$, this ideal is all of $\R(\A)$.
Indeed, fix $x_0\in B\setminus A$. For any $\alpha\in\Com(\A)$,
$\alpha(m)=B$ if and only if $x_0\in\alpha(m)$. Thus the index set of $B$
is a nonempty proper \ce\ set. Every such set occurs as the index set of $B$ for some
\comp\ numbering, and a reduction between two numberings is exactly a
many-one reduction between the corresponding index sets.

V'yugin~\cite[Corollary to Theorem~1]{Vyugin1973} constructed a
computable family of c.e.\ sets with no minimal computable numbering.
Badaev~\cite[Theorem~1.2]{Badaev1992Minimal} showed that such a family
can be chosen to be discrete, i.e., each member contains a finite set
contained in no other member. Let $\mathcal B$ be any computable family
of c.e.\ sets. Every computable numbering of $\mathcal B$ belongs to
$L_\kappa$. By repeating its values we obtain a \comp\ numbering of $\mathcal B$. By Proposition~\ref{bottom},
$\R(\mathcal B)$ has a least element. In Badaev's example this is its
only element, since a discrete family is an antichain.

See Ershov~\cite{Ershov1977} and the discussion
in~\cite[p.~31]{BadaevGoncharov2000} for the classical case of finite
families. A family of size less than $\kappa$ may contain an infinite
strictly increasing chain. In the construction of a principal numbering
below we take suprema of such chains at limit stages. Conversely, the
existence of a principal numbering implies that every nonempty
constructible chain has a supremum in the family.

\begin{theorem}\label{principal}
Suppose $|\A|<\kappa$. The following are equivalent.
\begin{enumerate}
\item $\A$ has a principal \comp\ numbering.
\item Every nonempty constructible chain in $(\A,\subseteq)$ has a supremum
in $\A$.
\end{enumerate}
Under $V=L$, (2) applies to all nonempty chains in $(\A,\subseteq)$.
\end{theorem}
\begin{proof}
Assume (2). For each $p\in\mathbb P$ and $e<\kappa$ define a
nondecreasing sequence $q_s=q_s(p,e)$ in $(\mathbb P,\preceq)$ as follows.
Let $q_0=p$. If there is an $r\in W_{e,s}\cap\mathbb P$ with $q_s\prec r$,
let $q_{s+1}$ be the first such $r$ in the ordinal ordering of $\mathbb P$.
Otherwise put $q_{s+1}=q_s$. At a nonzero limit $\lambda<\kappa$ let
$q_\lambda$ be the supremum of $\{q_s:s<\lambda\}$ in $(\mathbb P,\preceq)$.
This chain is constructible, so the supremum exists by (2) and can be found
by a bounded search. Put
\[
                      \alpha(p,e)=\bigcup_{s<\kappa}A_{q_s(p,e)} .
\]
These sets are uniformly \ce{} Since $|\mathbb P|<\kappa$, by regularity
the sequence $(q_s)_{s<\kappa}$ is eventually constant, say with value $q$.
Thus $\alpha(p,e)=A_q$. If $W_e=\varnothing$, then $\alpha(p,e)=A_p$.
Hence $\alpha\in\Com(\A)$.

Let $m\mapsto A_{b(m)}$ be any \comp\ numbering of $\A$. By
Lemma~\ref{labels}, given $m$ we can find a $p$ with $(m,p)\in U_b$ and
an index $e$ for $\{q:q\preceq b(m)\}$, uniformly in $m$. By induction,
$q_s(p,e)\preceq b(m)$ for every $s$, since at limits we take the
\emph{least} upper bound. As $b(m)\in W_e$, the eventual value of
$q_s(p,e)$ cannot be strictly below $b(m)$. Thus $m\mapsto(p,e)$ reduces
the given numbering to $\alpha$.

Conversely, suppose there is a nonempty constructible chain in
$(\mathbb P,\preceq)$ with no supremum. Working in $L$, choose a strictly
increasing cofinal sequence $(c_\xi)_{\xi<\lambda}$ in the chain. As long
as the elements already chosen are not cofinal, choose an element of the
chain strictly above all of them. Since $|\mathbb P|<\kappa$, we have
$\lambda<\kappa$, and since the chain has no greatest element, $\lambda$
is a nonzero limit ordinal. Let $Y$ be the possibly empty set of upper
bounds of the sequence in $\mathbb P$. For each $y\in Y$, choose
$v(y)\in Y$ with $y\npreceq v(y)$. Such a $v(y)$ exists, since otherwise
$y$ would be the supremum.
The sequence $(c_\xi)_{\xi<\lambda}$, the set $Y$ and the function $v$
are \fin.

Fix $\rho\in\Com(\A)$ and write $\rho(z)=A_{g(z)}$. We construct
$\alpha\in\Com(\A)$ with $\alpha\nle\rho$. For $\delta$ as in
Proposition~\ref{bottom}, put $\alpha(\operatorname{ev}(m))=\delta(m)$.
Let $n_e=\operatorname{od}(e)$. Enumerate $A_{c_0}$ into $\alpha(n_e)$.
If $\varphi_e(n_e)\downarrow=z$, enumerate $A_{c_\xi}$ into $\alpha(n_e)$
for each $\xi<\lambda$ as soon as
\[
                          (\forall\eta<\xi)\ c_\eta\preceq g(z).
\]
Simultaneously search for a $y\in Y$ with $y\preceq g(z)$. For the
first such $y$ found, enumerate $A_{v(y)}$ into $\alpha(n_e)$. By
Lemma~\ref{labels} the conditions are uniformly \ce, since \fin\
conjunctions of uniformly \ce\ conditions are \ce{}

Suppose $\varphi_e(n_e)\downarrow=z$. If $g(z)\notin Y$, let $\xi$ be
least with $c_\xi\npreceq g(z)$. The displayed condition holds for $\xi$,
even if $\xi$ is a limit, and fails for all larger ordinals. Moreover,
no $y\in Y$ satisfies $y\preceq g(z)$. Hence
$\alpha(n_e)=A_{c_\xi}\ne\rho(z)$. If $g(z)\in Y$, the search for $y$
succeeds, since $g(z)$ itself is a witness. As $v(y)\in Y$, we have
$\alpha(n_e)=A_{v(y)}$. Again $\alpha(n_e)\ne\rho(z)$, since
$y\preceq g(z)$ but $y\npreceq v(y)$. Finally, if $\varphi_e(n_e)$
diverges, then $\alpha(n_e)=A_{c_0}$. Thus $\alpha\in\Com(\A)$ and
$\alpha\nle\rho$.
\end{proof}

\begin{example}\label{finiteord}
Let $\mathcal F=\{n:n<\omega\}$ be the family of finite ordinals.
Since this chain has no upper bound
in $\mathcal F$, Theorem~\ref{principal} shows that $\mathcal F$ has
no principal numbering. Now adjoin the set $U_0=\omega+1=\omega\cup\{\omega\}$.
Every nonempty subchain of $\mathcal F\cup\{U_0\}$ either has a greatest
member or has supremum $U_0$. Thus the enlarged family has a principal
numbering, although $\bigcup\mathcal F=\omega$ is not a member.

Next adjoin $U_1=\omega\cup\{\omega+1\}$. The only upper bounds of
$\mathcal F$ in $\mathcal F\cup\{U_0,U_1\}$ are $U_0$ and $U_1$. They are
incomparable, since $\omega\in U_0\setminus U_1$ and $\omega+1\in U_1\setminus U_0$.
Their intersection is $\omega$. Thus $\mathcal F$ has no supremum in
this family, and by Theorem~\ref{principal} the family has no principal
numbering.
\end{example}

\pfpart{The family of all c.e.\ subsets of $\omega$}
Classically, $e\mapsto W_e^\omega$ is principal. On the other hand,
Khutoretskii~\cite[Corollary~3]{Khutoretskii1969Reducibility}
proved that $\mathcal C_\omega$ has infinitely many pairwise incomparable
computable Friedberg numberings. Each has minimal degree, since a reduction
to a one-to-one numbering of the same family must be onto and so has a
computable right inverse. Thus $\mathcal R_\omega(\mathcal C_\omega)$ has
no least degree.

The sequence $(W_e^\omega)_{e<\omega}$ belongs to $L_\kappa$, so by
repeating its terms we obtain a \comp\ numbering of $\mathcal C_\omega$.
Proposition~\ref{bottom} gives a least degree. To see that there is no
greatest degree, put $X=\omega\setminus K_\omega$. Consider the
constructible chain
\[
                      (X\cap n)_{n<\omega}
\]
of finite sets. Any upper bound in $\mathcal C_\omega$ contains $X$. For
each $m\notin X$, the set $\omega\setminus\{m\}$ is such an upper bound.
Thus the only possible supremum is $X$, which is not c.e. By
Theorem~\ref{principal}, $\mathcal C_\omega$ has no principal \comp\
numbering. The sequence $(X\cap n)_{n<\omega}$ belongs to $L$ but is
not uniformly c.e.\ in the ordinary sense, since its union is $X$.

\pfpart{Two chains of order type $\omega+1$}
Put $E_n=\{2i:i<n\}$ and $E=\bigcup_{n<\omega}E_n$. Consider the families
\[
   \mathcal F=\{E_n:n<\omega\}\cup\{\omega\},\qquad
   \mathcal G=\{E_n:n<\omega\}\cup\{E\}.
\]
By Lemma~\ref{labels} and Theorem~\ref{principal}, the semilattices
$\R(\mathcal F)$ and $\R(\mathcal G)$ are isomorphic and both have a
greatest element. Classically,
$\mathcal F$ has no principal numbering by Lachlan's closure
condition~\cite{Lachlan1964}, since the uniformly computable increasing
sequence $(E_n)_{n<\omega}$ has union $E\notin\mathcal F$. Badaev,
Goncharov and Sorbi~\cite[Example~1.2]{BGS2003} apply the same condition to
the family of all finite sets. For $\mathcal G$ the computable numbering
$\nu(e)=\bigcup_{m\in W_e^\omega}E_{m+1}$ is principal. Indeed, given
a computable numbering $\alpha$ of $\mathcal G$, we obtain a $\nu$-index
of $\alpha(n)$ uniformly in $n$ by taking a c.e.\ index of
$\{m:2m\in\alpha(n)\}$.

\pfpart{Constructible chains} The restriction to constructible chains
in Theorem~\ref{principal} cannot in general be dropped. Suppose
$\kappa>\omega_1^L$ and there is a nonconstructible real. Take all the
constructible reals in $[0,1]$, identifying each with its strict lower cut
in a fixed computable enumeration of the rationals. In $L$, the continuum
hypothesis gives a listing of these cuts without repetition indexed by
$\omega_1^L$. This sequence has hereditary cardinality $\omega_1^L$
in $L$, so it belongs to $H_\kappa^L=L_\kappa$ and can serve as a
parameter in a \comp\ numbering. In $V$ the family still has size less than $\kappa$,
since $|\omega_1^L|<\kappa$. Every nonempty constructible chain has a
supremum by completeness of the reals in $L$. On the other hand, if
$r\in(0,1)$ is nonconstructible, the cuts corresponding to the rationals in
$[0,r)$ have no supremum in this family, by density of the rationals.

For families of cardinality $\kappa$, the existence of a principal
numbering implies closure under unions of uniformly \ce\ increasing
sequences of length $\kappa$ (cf.\ Lachlan~\cite{Lachlan1964}).

\begin{proposition}\label{union}
Suppose $\A$ has a principal numbering and $(A_i)_{i<\kappa}$ is a
uniformly \ce\ increasing sequence of members of $\A$. Then
$\bigcup_{i<\kappa}A_i\in\A$.
\end{proposition}
\begin{proof}
Suppose $\bigcup_{i<\kappa}A_i\notin\A$. Fix $\rho\in\Com(\A)$. We
construct $\alpha\in\Com(\A)$ with $\alpha\nle\rho$. Put
$\alpha(\operatorname{ev}(m))=\rho(m)$ and let $n_e=\operatorname{od}(e)$.
Enumerate $A_0$ into $\alpha(n_e)$. If $\varphi_e(n_e)$ diverges, then
$\alpha(n_e)=A_0$.

Suppose $\varphi_e(n_e)\downarrow=z$. Let $A_{j,s}$ and $\rho_s(z)$ be
the stage-$s$ approximations. Once we have begun enumerating $A_i$ into
$\alpha(n_e)$, begin enumerating $A_{i+1}$ into $\alpha(n_e)$ as soon as
\[
         \bigcup_{j\leq i} A_{j,i}\subseteq\rho(z)
                   \qquad\text{and}\qquad \rho_i(z)\subseteq A_i .
\]
The sets on the left of the inclusions are \fin\ and fixed by $i$ and $z$.
At a nonzero limit $\lambda<\kappa$, begin enumerating $A_\lambda$ into
$\alpha(n_e)$ as soon as the enumerations of all preceding sets have begun.
Once we begin enumerating a set into $\alpha(n_e)$, we continue
copying it at all later stages.

Write $T(i,z)$ for the conjunction of the two displayed inclusions.
Once $\varphi_e(n_e)$ has converged to $z$, the enumeration of $A_i$
eventually begins if and only if $(\forall j<i)\,T(j,z)$. This is a
\fin\ conjunction of uniformly \ce\ conditions, as in
Section~\ref{indices}, item~(2).

If all these enumerations began, the first inclusion would give
$\bigcup_{j<\kappa}A_j\subseteq\rho(z)$, since each element of $A_j$
belongs to some $A_{j,i}$ with $i\geq j$. The second inclusion would give
$\rho(z)\subseteq\bigcup_{i<\kappa}A_i$, contrary to our assumption.
By regularity and the rule at limits, the least index for which the
enumeration never begins is a successor, say $i+1$. Thus $\alpha(n_e)=A_i$.
If $\rho(z)=A_i$, both inclusions would hold at $i$ and the enumeration
of $A_{i+1}$ would begin. Hence $\alpha(n_e)\ne\rho(z)$, as required.
\end{proof}

For instance, taking $A_i=i$ shows that the family of all \fin\ subsets of
$\kappa$ has no principal numbering.

\subsection{A disjoint union of two-element chains}

We now consider families of cardinality $\kappa$ whose inclusion ordering
is a disjoint union of $\kappa$ many two-element chains.
Fix a \comp\ bijection $(x,b)\mapsto u_{x,b}$ from $\kappa\times 2$ onto
$\kappa$. Put $U_x=\{u_{x,0},u_{x,1}\}$, and for each
$f:\kappa\longrightarrow 2$ let
\[
                \A_f=\{U_x:x<\kappa\}\cup\big\{\{u_{x,f(x)}\}:x<\kappa\big\}.
\]
For any $f,g:\kappa\longrightarrow 2$, the permutation of $\kappa$ which
interchanges $u_{x,0}$ and $u_{x,1}$ whenever $f(x)\ne g(x)$ and fixes
all other points maps $\A_f$ onto $\A_g$.

\begin{theorem}\label{twochains}
There are two \comp\ families of the form $\A_f$, one of which has both a
principal numbering and a Friedberg numbering, while the other has neither.
The latter family has a positive \comp\ numbering.
\end{theorem}
\begin{proof}
Write $t_x=u_{x,0}$ and $a_x=u_{x,1}$. For the first family take $f$
constantly zero. The sets $\{t_x\}$ and $U_x$, $x<\kappa$, give a
Friedberg numbering. A principal numbering $\alpha$ is given by
\[
     \alpha(0,x)=U_x,\qquad
     \alpha(1,\pair{x,e})=\{t_x\}\cup\{a_x:W_e\ne\varnothing\}.
\]
Let $\beta\in\Com(\A_f)$. Given $m$, wait until an element of some $U_x$
enters $\beta(m)$. Uniformly in $m$ we can find an $e$ such that
$W_e\ne\varnothing$ if and only if $a_x\in\beta(m)$. Then
$m\mapsto(1,\pair{x,e})$ reduces $\beta$~to~$\alpha$.

For the second family, let $(R_j)_{j<\kappa}$ be a uniform enumeration of
the \ce\ binary relations and put $\Gamma_j(z)=\{u:(z,u)\in R_j\}$.
Let $n_e=\operatorname{od}(e)$. For each $j$ such that $\Gamma_j$
numbers $\A_f$, we shall obtain a uniformly \ce\ sequence
$(S_e)_{e<\kappa}$ of singletons in $\A_f$ for which no \comp\ function
$h$ satisfies $\Gamma_j(h(n_e))=S_e$ for all $e$.

For $x=\pair{j,e}$ consider the two conditions
\begin{align*}
 \Phi_x &\quad\Longleftrightarrow\quad (\exists z)\,[\varphi_e(n_e)\downarrow=z
                                      \ \&\ t_x\in\Gamma_j(z)],\\
 \Psi_x &\quad\Longleftrightarrow\quad (\exists z)\,[\varphi_e(n_e)\downarrow=z
                                      \ \&\ U_x\subseteq\Gamma_j(z)] .
\end{align*}
We set $f(x)=1$ if $\Phi_x$ holds and $\Psi_x$ fails, and set $f(x)=0$
otherwise. Let $f_0(x)=0$. For $s>0$ put $f_s(x)=1$ if $\Phi_x$ holds
and $\Psi_x$ fails for the approximations at stage $s$, and put $f_s(x)=0$
otherwise. Since $t_x\in U_x$, at every stage at which $\Psi_x$ holds,
$\Phi_x$ holds as well. Thus $f_s(x)$ changes at most twice, from $0$
to $1$ and back to $0$.

Define $\gamma(0,x)=U_x$ and
\[
     \gamma(1,\pair{x,s})=
     \begin{cases}
       \{u_{x,f_s(x)}\} &\text{if }f_t(x)=f_s(x)\text{ for all }t\geq s,\\
       U_x &\text{otherwise}.
     \end{cases}
\]
These sets are uniformly \ce, since we first enumerate $u_{x,f_s(x)}$
and add the other element of $U_x$ if $f_t(x)\ne f_s(x)$ for some $t>s$.
Since $f_s(x)$ is eventually equal to $f(x)$, the sets obtained for each
$x$ are precisely $U_x$ and $\{u_{x,f(x)}\}$. To see that $\gamma$ is
positive, let $s\leq t$. Then $\gamma(1,\pair{x,s})=\gamma(1,\pair{x,t})$
if and only if $f_r(x)$ is constant for $r\in[s,t]$ or both sets equal
$U_x$. The first condition is \comp. Equality with $\gamma(0,x)=U_x$
is \ce, since it suffices that both elements of $U_x$ be enumerated.
Sets corresponding to distinct $x$ are never equal.

Fix a $j$ such that $\Gamma_j$ numbers $\A_f$. For each $x=\pair{j,e}$,
$\Phi_x$ implies $\Psi_x$. Indeed, otherwise $\Gamma_j(\varphi_e(n_e))$
would contain $t_x$ and omit $a_x$, whereas $\{a_x\}$ and $U_x$ would be
the only members of $\A_f$ meeting $U_x$. Thus $\{t_{\pair{j,e}}\}\in\A_f$
for every $e$. Put $S_e=\{t_{\pair{j,e}}\}$ and let
\[
  \alpha(\operatorname{ev}(m))=\gamma(m),\qquad
  \alpha(n_e)=S_e.
\]
If $\Gamma_j(\varphi_e(n_e))=S_e$, then for $x=\pair{j,e}$, $\Phi_x$
would hold and $\Psi_x$ would fail, a contradiction. Hence
$\alpha\nle\Gamma_j$.

Finally, a Friedberg numbering $\beta$ of $\A_f$ would make $f$ \comp.
Given $x$, find distinct indices $m,n$ such that $\beta(m)$ and $\beta(n)$
both meet $U_x$. Wait until one of these sets, say $\beta(m)$, contains
both elements of $U_x$. Then $\beta(n)=\{u_{x,f(x)}\}$, so the element
already enumerated into $\beta(n)$ determines $f(x)$. But if $f$ were
\comp, interchanging $u_{x,0}$ and $u_{x,1}$ whenever $f(x)=1$ in the
construction for the first family would give a principal numbering of
$\A_f$.
\end{proof}

The next proposition characterizes the functions $f$ for which $\A_f$
is \comp\ and gives the number of Friedberg degrees in $\R(\A_f)$.

\begin{proposition}\label{selectors}
Let $f:\kappa\longrightarrow 2$. The following are equivalent.
\begin{enumerate}
\item $\A_f$ has a \comp\ numbering.
\item $\A_f$ has a positive \comp\ numbering.
\item There is a uniformly \comp\ sequence $(f_s)_{s<\kappa}$ of functions
from $\kappa$ to $2$ so that for each $x$, $f_s(x)=f(x)$ for all
sufficiently large $s$.
\end{enumerate}
If $\A_f$ is \comp, then $\R(\A_f)$ has exactly one Friedberg degree
if $f$ is \comp, and none otherwise.
If $\{x:f(x)=1\}$ is \ce, then $\A_f$ has a principal numbering.
\end{proposition}
\begin{proof}
Let $\beta\in\Com(\A_f)$. At stage $s$ let $m<s$ be the least index
such that $\beta_s(m)\cap U_x$ is a singleton, say $\{u_{x,b}\}$, and
put $f_s(x)=b$. If no such $m$ exists, put $f_s(x)=0$. Let $n$ be the
least $\beta$-index of $\{u_{x,f(x)}\}$. By regularity, for all
sufficiently large $s$ we have $\beta_s(m)\cap U_x=\beta(m)\cap U_x$
for every $m\leq n$. If also $s>n$, the index chosen at stage $s$ is $n$.
This proves (3). The construction of $\gamma$ in Theorem~\ref{twochains}
works for any uniformly \comp\ approximation $(f_s)_{s<\kappa}$ to $f$
which is eventually constant at each $x$. Thus (3) implies (2), and
clearly (2) implies (1).

Given a Friedberg numbering, the search at the end of the preceding proof
computes $f(x)$ and the indices of both $\{u_{x,f(x)}\}$ and $U_x$,
uniformly in $x$. Conversely, if $f$ is \comp, these sets give a Friedberg
numbering. To reduce one Friedberg numbering to another, first find $x$
from any element of the given set. The search in the first numbering
determines which of the two sets has the given index, and the search in
the second gives the corresponding index.

For the last assertion, let $S=\{x:f(x)=1\}$ be \ce{} Take a numbering
consisting of the sets $U_x$ and the sets
\begin{align*}
 A_{x,e}&=
 \begin{cases}
   \{u_{x,0}\} &\text{if }x\notin S\text{ and }W_e=\varnothing,\\
   U_x &\text{otherwise},
 \end{cases}\\
 B_{x,s,e}&=
 \begin{cases}
   \{u_{x,1}\} &\text{if }x\in S_s\text{ and }W_e=\varnothing,\\
   U_x &\text{otherwise}.
 \end{cases}
\end{align*}
These sets are uniformly \ce\ and belong to $\A_f$. If $W_e=\varnothing$,
then $A_{x,e}=\{u_{x,0}\}$ for $x\notin S$ and $B_{x,s,e}=\{u_{x,1}\}$
for $x\in S_s$. Thus every member of $\A_f$ occurs.

Let $\beta\in\Com(\A_f)$. Given $m$, wait until some $u_{x,b}$ enters
$\beta(m)$ and find an $e$ such that $W_e\ne\varnothing$ if and only if
$u_{x,1-b}\in\beta(m)$. If $b=0$, map $m$ to the index of $A_{x,e}$.
If $b=1$, wait for the first stage $s$ at which $x\in S_s$ or
$U_x\subseteq\beta_s(m)$. If $x\in S_s$, map $m$ to the index of
$B_{x,s,e}$, and otherwise to the index of $U_x$. Such a stage exists
since, for $x\notin S$, the only member of $\A_f$ containing $u_{x,1}$
is $U_x$.
\end{proof}

To count changes at limit stages as well as at successor stages, for
$n<\omega$ we say that $(f_s)_{s<\kappa}$ changes at
most $n$ times at $x$ if there are no stages $s_0<\cdots<s_{n+1}<\kappa$
with $f_{s_i}(x)\ne f_{s_{i+1}}(x)$ for each $i\leq n$.

Let $(f_s)_{s<\kappa}$ be a uniformly \comp\ approximation to $f$ as in
Proposition~\ref{selectors}(3), with $f_0(x)=0$ for all $x$.
If $f_s(x)$ never changes at any $x$, then
$\A_f$ has both a principal and a Friedberg numbering. If $f_s(x)$ changes
at most once at each $x$, then $f(x)=1$ if and only if
$(\exists s)\,f_s(x)=1$. Thus $\{x:f(x)=1\}$ is \ce, so $\A_f$ has
a principal numbering by Proposition~\ref{selectors}. Taking $f$ to be
the characteristic function of $K$ shows that $\A_f$ need not have a Friedberg numbering. If $f_s(x)$
changes at most twice at each $x$, then $\A_f$ need not have a principal
numbering either, by the proof of Theorem~\ref{twochains}.

If $\A_f$ is \comp, then $\R(\A_f)$ has at most one Friedberg degree by
Proposition~\ref{selectors}. We show that it has exactly $\kappa$ minimal
degrees.

\begin{theorem}\label{blockind}
If $\A_f$ is \comp, then there is a uniformly \comp\ sequence
$(\beta_i)_{i<\kappa}$ of positive numberings of $\A_f$ so that
\[
                    \beta_i\nle\bigoplus_{j\ne i}\beta_j\qquad(i<\kappa).
\]
Consequently, $\R(\A_f)$ has exactly $\kappa$ minimal degrees.
\end{theorem}
\begin{proof}
Fix an approximation as in Proposition~\ref{selectors}(3). For every
$j$, put $\beta_j(\operatorname{ev}(x))=U_x$ and use the remaining
indices $n(x,s)=\operatorname{od}(\pair{x,s})$ for $x,s<\kappa$.
Fix a uniform coding of the sums $\bigoplus_{j\ne i}\beta_j$, $i<\kappa$.

For $x=\pair{i,e}$ we ensure that $\varphi_e$ does not reduce $\beta_i$
to $\bigoplus_{j\ne i}\beta_j$. Let $c$ be the least stage from which
$f_s(x)$ is constant. As in Theorem~\ref{twochains}, we shall have
$\beta_i(n(x,c))=\{u_{x,f(x)}\}$. A reduction must map $n(x,c)$ to an
index $(j,n(x,t))$ with $j\ne i$. We ensure that if $\varphi_e$ maps
$n(x,c)$ to such an index, then $\beta_j(n(x,t))=U_x$.

At stage $s$ let
\[
             c_s(x)=\min\{r\leq s:(\forall t\in[r,s])\ f_t(x)=f_s(x)\}.
\]
Then $c_s(x)=c$ for all $s\geq c$. Put $d_s(x)=1$ if by stage $s$
\[
               \varphi_e(n(x,c_s(x)))\downarrow=(j,n(x,t))
                       \quad\text{with } j\ne i\text{ and }t<s
\]
in the coding of $\bigoplus_{j\ne i}\beta_j$. Otherwise put $d_s(x)=0$.
Since the input to this computation is eventually fixed, $d_s(x)$ is
eventually constant as well.

For $x=\pair{i,e}$ let
\[
                   \ell_{j,s}(x)=
                   \begin{cases}
                    (f_s(x),0) & \text{if }j=i,\\
                    (f_s(x),d_s(x)) & \text{if }j\ne i.
                   \end{cases}
\]
Define
\[
  \beta_j(n(x,s))=
  \begin{cases}
    \{u_{x,f_s(x)}\} &\text{if }\ell_{j,t}(x)=\ell_{j,s}(x)
                         \text{ for all }t\geq s,\\
    U_x &\text{otherwise}.
  \end{cases}
\]
As in Theorem~\ref{twochains}, the $\beta_j$ are uniformly \comp.
Since $\ell_{j,s}(x)$ is eventually constant in $s$, the singleton
$\{u_{x,f(x)}\}$ occurs in $\beta_j$ and $\{u_{x,1-f(x)}\}$ does not.
For $s\leq t$ we have $\beta_j(n(x,s))=\beta_j(n(x,t))$ if and only if
$\ell_{j,r}(x)$ is constant for $r\in[s,t]$ or both sets equal $U_x$.
Hence each $\beta_j$ is positive.

Suppose $\varphi_e$ is a reduction. Since
$\beta_i(n(x,c))=\{u_{x,f(x)}\}$, we have
$\varphi_e(n(x,c))=(j,n(x,t))$ for some $j\ne i$ with
$\beta_j(n(x,t))=\{u_{x,f(x)}\}$. Thus $f_r(x)$ is constant for $r\geq t$,
so $t\geq c$ and $c_t(x)=c$. The strict inequality in the definition of
$d_s(x)$ now gives $d_t(x)=0$. Indeed, the computation on $n(x,c_t(x))$
has value $(j,n(x,t))$, whereas $d_t(x)=1$ requires a value
$(j,n(x,t'))$ with $t'<t$. For all sufficiently large $s>t$ this
computation has converged by stage $s$ and $d_s(x)=1$. Hence
$\beta_j(n(x,t))=U_x$, a contradiction.

By Corollary~\ref{positive}, each $\beta_i$ is minimal. They are pairwise
inequivalent, and there are only $\kappa$ indices of numberings. In particular,
$\R(\A_f)$ has no least element.
\end{proof}

In fact, $\beta_i$ and $\bigoplus_{j\ne i}\beta_j$ have no common lower
bound. By minimality such a bound would be equivalent to $\beta_i$,
contrary to independence. We can also require every $\beta_i$ to be
undecidable. By Corollary~\ref{positive} and Proposition~\ref{selectors},
at most one $\beta_i$ is decidable. If there is such an $i$, take a
\comp\ bijection $h$ of $\kappa$ onto $\kappa\setminus\{i\}$, using $i$
as a parameter. The sequence $(\beta_{h(j)})_{j<\kappa}$ is still
uniformly \comp\ and independent, since
$\bigoplus_{j\ne k}\beta_{h(j)}\leq\bigoplus_{\ell\ne h(k)}\beta_\ell$
via $(j,x)\mapsto(h(j),x)$.

\section{Numberings of the family of all \texorpdfstring{$\kappa$}{kappa}-c.e. sets}
\label{all}

By the $s$-$m$-$n$ theorem, $e\mapsto W_e$ is a principal numbering
of $\C$. Corollary~\ref{fried} gives the analogue of Friedberg's
theorem~\cite[Theorem~3]{Friedberg1958}. For a general admissible ordinal
$\alpha$, Li~\cite{Li2013} showed that a Friedberg numbering exists if and
only if the tame $\Sigma_2$-projectum of $\alpha$ equals its
$\Sigma_2$-cofinality. For related results on numberings over admissible
structures, see Kalimullin, Puzarenko and Faizrahmanov~\cite{KPF2020} and
Puzarenko~\cite{Puzarenko2026}.

\begin{definition}\label{relnotation}\leavevmode
\begin{enumerate}
\item Here and below $\Pi_2$ means $\Pi_2$ over $L_\kappa$, with parameters
from $L_\kappa$. We use the normal~form
\[
 x\in N\quad\Longleftrightarrow\quad(\forall u<\kappa)\,\Theta(x,u)
\]
for some \ce\ relation $\Theta$, where we code tuples by ordinals as usual.

\item Following~\cite[Definition~2.1(4)]{ALMS2022}, we write $E\oplus F$
for the \emph{uniform join} of equivalence relations $E$ and $F$. It agrees
with $E$ on the first column and with $F$ on the second, and no element of
one column is equivalent to any element of the other.

\item We say that an equivalence relation is \emph{$2$-bounded} if all its
classes have size at most two (cf.~\cite[Definition~6.1]{GaoGerdes2001}).
For $N\subseteq\kappa$, let $F_N$ be the equivalence relation on
$\kappa\times 2$ which identifies $(x,0)$ with $(x,1)$ if and only if $x\in N$,
making no other identifications. Thus $F_N$ is $2$-bounded.
\item A partition $(\Lambda_i)_{i<\kappa}$ of $\kappa$ into \fin\ sets is
\emph{effective} if there are \comp\ functions $f$ and $g$ such that
$x\in\Lambda_{f(x)}$ for every $x$ and $g(i)$ is a code for $\Lambda_i$
for every $i$.
\end{enumerate}
\end{definition}

The kernel of every \comp\ numbering $\alpha$ is $\Pi_2$. Indeed, by
regularity, $x\,\theta_\alpha\,y$ if and only if for each $s<\kappa$
there is a $t<\kappa$ such that
\[
        \alpha_s(x)\subseteq\alpha_t(y)\quad\text{and}\quad
        \alpha_s(y)\subseteq\alpha_t(x).
\]

For $\kappa$-ceers $E,F$, the degree of $E\oplus F$ need not be the
least upper bound of the degrees of $E$ and $F$ in $\Ceers$.
For instance, the uniform join of two equivalence relations each having
one class has two classes. We use the even and odd columns of
Section~\ref{sec:sums} for the uniform join. For every $N$ we code $(x,0)$
and $(x,1)$ in $F_N$ by $\operatorname{ev}(x)$ and $\operatorname{od}(x)$,
respectively.

\begin{theorem}\label{realization}
Let $E$ be an equivalence relation on $\kappa$ satisfying one of the
following conditions.
\begin{enumerate}
\item $E$ is a $\kappa$-ceer.
\item The complement of $E$ is \ce{}
\item $E$ is $\Pi_2$ and refines an effective partition into \fin\ sets. In
particular, we may take $E=F_N$ for any $\Pi_2$ set $N$.
\end{enumerate}
Then there is a uniformly \comp\ sequence $(\alpha_i)_{i<\kappa}$ in $\Com(\C)$
with $\theta_{\alpha_i}=E\oplus\Id$ for every $i<\kappa$ such that
\[
 \alpha_i\quad\text{and}\quad\bigoplus_{j\ne i}\alpha_j
 \quad\text{have no common lower bound in }\R(\C)\qquad(i<\kappa). \tag{1}\label{disj}
\]
In particular, the principal ideals generated by the degrees of the
$\alpha_i$ are pairwise disjoint.
\end{theorem}

\subsection{Extending a numbering of a subfamily}

We construct the $\alpha_i$ so that the restriction of each $\alpha_i$
to the first column has kernel $E$, each remaining set occurs exactly
once in the second column, and~\eqref{disj} holds.

We modify an argument of Kummer~\cite{Kummer1990}. If a set being
enumerated appears to have another index, we extend the part enumerated
so far to a new member of the family
\[
 \mathcal P=\{P\subseteq\kappa:P\in L_\kappa,\ 1\in P
                   \text{ and }P\text{ has a largest element}\}.
\]
We fix a one-to-one \comp\ enumeration of the least codes of members
of $\mathcal P$ in our enumeration of $L_\kappa$. Each \fin\ subset of
$\kappa$ has $\kappa$ many extensions in $\mathcal P$, since we can
adjoin $1$ and any sufficiently large ordinal. We also use the family
\[
 \mathcal M=\{\{m\}:m<\kappa\text{ is odd and }m\ne 1\}.
\]
The singletons in $\mathcal M$ will be used to satisfy~\eqref{disj}.

\begin{lemma}\label{pool}
There is a uniformly \ce\ sequence $(V_e)_{e<\kappa}$ whose range is
$\C\setminus(\mathcal P\cup\mathcal M)$.
\end{lemma}
\begin{proof}
A \ce\ set with a largest element is constructible and bounded in $\kappa$.
Since $\kappa$ is a cardinal in $L$, the set has size less than $\kappa$
there and belongs to $L_\kappa$ by Lemma~\ref{L}. Hence
$\C\setminus\mathcal P$ consists of the \ce\ sets which do not contain
$1$ and those which have no largest element. The former are the sets
$W_e\setminus\{1\}$. To enumerate the latter we use the sets
\[
 \bigcup\{D\in L_\kappa:D\subseteq W_e\text{ and }D\text{ has no largest element}\}.
\]
The condition $D\subseteq W_e$ is uniformly \ce\ for \fin\ $D$, and the union
has no largest element. Suppose $W_e$ itself has no largest element. Given
$x\in W_e$, we can choose in $L$ a strictly increasing $\omega$-sequence in
$W_e$ starting with $x$. Since $\omega<\kappa$, its range is \fin, and so
$x$ belongs to the union. Thus in this case the union is $W_e$.

In each sequence replace $X$ by $\varnothing$ unless $X$ contains $1$,
an even ordinal or two distinct elements. The sequences remain uniformly
\ce, since we can begin enumerating $X$ as soon as one of these conditions
holds. This replaces precisely the members of $\mathcal M$ by
$\varnothing$ and gives the required enumeration.
\end{proof}

The next lemma extends a numbering of a subfamily of $\C$ to numberings
of $\C$ in which each additional set has exactly one index. At stage $s$
we compare $V_e$ with only those sets $R_x$ for which $x\in\ell(e,s)$.

\begin{lemma}\label{extension}
Let $(V_e)_{e<\kappa}$ be as in Lemma~\ref{pool}, and let $J\subseteq\kappa$
be \comp\ with $|J|=|\kappa\setminus J|=\kappa$. Suppose $(R_x)_{x\in J}$
is a uniformly \ce\ sequence of sets of even ordinals, possibly with
repetitions. Suppose also that some \comp\ function takes $(e,s)$ to a
code for a \fin\ set $\ell(e,s)\subseteq J$ with the following properties.
\begin{enumerate}[label=(\alph*)]
\item If $V_e\in\{R_x:x\in J\}$, there is an $x\in J$ with $R_x=V_e$
and $x\in\ell(e,s)$ for all sufficiently large $s$.
\item Otherwise, there is a $\rho<\kappa$ such that for all sufficiently
large $s$ and all $x\in \ell(e,s)$,
\[
                    V_{e,s}\cap\rho\ne R_{x,s}\cap\rho.
\]
\end{enumerate}
Then there is a uniformly \comp\ sequence $(\alpha_i)_{i<\kappa}$
in $\Com(\C)$ satisfying~\eqref{disj} such that, for every $i<\kappa$,
$\alpha_i(x)=R_x$ for $x\in J$ and $\alpha_i\upharpoonright(\kappa\setminus J)$
is a one-to-one enumeration of $\C\setminus\{R_x:x\in J\}$.
\end{lemma}
\begin{proof}
In each $\alpha_i$ we reserve the indices in $J$, putting $\alpha_i(x)=R_x$ for $x\in J$. These sets contain only
even ordinals, so none belongs to $\mathcal P\cup\mathcal M$. A new index
in $\alpha_i$ is the least unused element of $\kappa\setminus J$.
In one case below we also require that it differ from a given index.
For each $i$ we record which members of $\mathcal P$ have already
been assigned indices in $\alpha_i$.

\pfpart{Copying $V_e$}
For each pair $(i,e)$, if there is no current index for copying $V_e$ in
$\alpha_i$, choose a new one, say $n$. Let $h$ be the order type of the
previous cancellations for $(i,e)$. At stage $s$ check whether $V_{e,s}$
agrees below $h$ with any of the sets
\[
              V_{b,s}\quad(b<e),\qquad R_{x,s}\quad(x\in \ell(e,s)).
\]
If so, extend the set enumerated so far into $\alpha_i(n)$ to a member of
$\mathcal P$ not yet assigned an index in $\alpha_i$, and cancel $n$
as the index for copying $V_e$. Otherwise, enumerate all of $V_{e,s}$
into $\alpha_i(n)$. After cancellation we choose a new index at the next
stage. At a limit stage, an index chosen earlier and not cancelled is still
current. If cancellations were cofinal below the limit, we choose a new
index, counting all previous cancellations in $h$.

\pfpart{Enumerating $\mathcal P$}
For each $i$, in the order of the one-to-one enumeration of $\mathcal P$,
we give each $P\in\mathcal P$ a new index in $\alpha_i$ unless it has
already been assigned one.

\pfpart{Separating the principal ideals}
Fix, uniformly in $i$, a \comp\ bijection from $\kappa$ onto
$(\kappa\setminus\{i\})\times\kappa$ to code the sum
$\bigoplus_{j\ne i}\alpha_j$.
If $\varphi_p$ reduces a numbering of $\C$ to $\alpha_i$ and $n$ is the
only $\alpha_i$-index of some set, then $n\in\ran(\varphi_p)$.

Fix a \comp\ bijection between the pairs $(p,q)$ and the singletons in
$\mathcal M$. For each $(i,p,q)$ choose a new index $n$ in $\alpha_i$
and enumerate $m$ into $\alpha_i(n)$, where $\{m\}$ corresponds to
$(p,q)$. We choose $n$ only once for each triple $(i,p,q)$ and keep it
fixed while searching for a $t$ such that
\[
 \varphi_p(t)\downarrow=n,\qquad
 \varphi_q(t)\downarrow\ \text{with value coding }(j,y)
                  \text{ in the sum over }j\ne i.
\]
If such a $t$ is found, choose a $P\in\mathcal P$ containing $m$ which
has not been assigned an index in either $\alpha_i$ or $\alpha_j$.
Extend $\alpha_i(n)$ to $P$, let $\alpha_j(y')=P$ for a new index
$y'\ne y$, and let $\alpha_i(n')=\{m\}$ for a new index $n'$.
We act at most once for $(i,p,q)$. If no such $t$ exists, then
$\alpha_i(n)=\{m\}$.

\pfpart{Stages}
At stage $s$ we consider the copying and diagonalization strategies in
order of their codes up to and including $s$, and the first $s+1$
members of $\mathcal P$ for each $\alpha_i$ with $i\leq s$.
An assignment of $P$ in $\alpha_j$ is recorded immediately, even if
$j>s$. All the data at stage $s$ are \fin. In particular, fewer than
$\kappa$ members of $\mathcal P$ have been
assigned indices in any two numberings. Hence every search for an unused
extension terminates. Each element of $\kappa\setminus J$ is eventually
used in every $\alpha_i$, since the initial assignments of the singletons
alone select the least unused index $\kappa$ many times.

\pfpart{Verification}
Suppose that $V_e=V_b$ for some $b<e$ or that $V_e=R_x$ for some
$x\in J$. In the latter case choose $x$ as in (a). For each index chosen
for $(i,e)$, the value of $h$ is fixed until cancellation. The two
approximations eventually agree below $h$, and the comparison is made
at every sufficiently late stage. Hence every such index is cancelled.

Now suppose $V_e\notin\{R_x:x\in J\}$ and $V_e\ne V_b$ for all $b<e$.
By regularity, we may choose $\rho$ as in (b) large enough that
$V_e\cap\rho\ne V_b\cap\rho$ for every $b<e$. From some stage on, these
inequalities hold for the stage approximations and so do those in (b).
An index chosen thereafter with $h\geq\rho$ cannot be cancelled. If every
index were cancelled, there would be $\kappa$ cancellations and $h$ would
eventually reach $\rho$, a contradiction. Thus $V_e$ has exactly one
index in $\alpha_i$. By construction each member of
$\mathcal P\cup\mathcal M$ also has exactly one index in $\alpha_i$.

Finally, suppose $\varphi_p$ and $\varphi_q$ reduce the same numbering
of $\C$ to $\alpha_i$ and $\bigoplus_{j\ne i}\alpha_j$, respectively.
For the index $n$ chosen for $(i,p,q)$, the set $\alpha_i(n)$ has no
other index in $\alpha_i$, whether it is $\{m\}$ or a member of $\mathcal P$.
Hence $n\in\ran(\varphi_p)$, and since $\varphi_q$ is total, our search
succeeds. For the $t$ found we have $\alpha_i(\varphi_p(t))=P$, whereas
$\varphi_q(t)$ codes $(j,y)$ with $\alpha_j(y)\ne P$, since the unique
$\alpha_j$-index of $P$ is $y'\ne y$. This proves~\eqref{disj}.
\end{proof}

\begin{proof}[Proof of Theorem~\ref{realization}]
In Lemma~\ref{extension} let $J$ consist of the first column, together
with one index $*$ from the second column in Case~(2) only. We identify
$x$ with its index $\operatorname{ev}(x)$ in the first column when writing
$R_x$ and $\ell(e,s)$. In this notation we require that $R_x=R_y$ if
and only if $x\,E\,y$ for all $x,y<\kappa$. We verify (a) and (b) in
each case.

\pfpart{Case (1)}
Let $R_x=\{\operatorname{ev}(y):y\,E\,x\}$. At the first stage $s$
at which $V_{e,s}$ contains an even ordinal, let $\operatorname{ev}(y)$ be
the least even ordinal in $V_{e,s}$. Let $\ell(e,s)=\{y\}$ from this
stage on, and $\ell(e,s)=\varnothing$ before it. If $V_e=R_x$, then
$y\,E\,x$, so $R_y=R_x$. If $V_e$ differs from every $R_x$,
(b) holds since $\ell(e,s)$ is eventually constant and has at most one
element.

\pfpart{Case (2)}
Let $R_x=\{\operatorname{ev}(y):\neg(y\,E\,x)\}$. If $V_e$ omits an even
ordinal, we compare it with $R_y$ for the least $y$ with
$\operatorname{ev}(y)\notin V_e$. To cover the case where no such $y$
exists, let $R_*=\{\operatorname{ev}(y):y<\kappa\}$. This set differs
from every $R_x$, since $\operatorname{ev}(x)\notin R_x$.

More precisely, let $\ell(e,s)=\{*,y_s\}$,
where $y_s$ is least with $\operatorname{ev}(y_s)\notin V_{e,s}$. Such a
$y_s$ exists since $V_{e,s}$ is bounded. If any even ordinal is missing
from $V_e$, then $y_s$ stabilizes at the least $y$ with
$\operatorname{ev}(y)\notin V_e$. In particular, if $V_e=R_x$, then
$y\,E\,x$ and $R_y=R_x$. If all even ordinals belong to $V_e$, then either
$V_e=R_*$ or a single odd ordinal in $V_e$ distinguishes it from every
$R_x$ and from $R_*$. This gives both (a) and (b).

\pfpart{Case (3)}
Write $x\,E\,y$ if and only if $(\forall u<\kappa)\,\Theta(x,y,u)$, where
$\Theta$ is \ce{} Restricting the quantifier to $u<h$ need not give a
transitive relation, so we pass to the equivalence relation generated
by the resulting pairs. More precisely, for $h<\kappa$ let $E_{i,h}$
be the equivalence relation on $\Lambda_i$ generated by all pairs
$x,y\in\Lambda_i$ satisfying
\[
            (\forall u<h)\bigl(\Theta(x,y,u)\ \land\ \Theta(y,x,u)\bigr).
\]
The displayed condition is a \fin\ conjunction of \ce\ conditions.
Two elements of $\Lambda_i$ are $E_{i,h}$-equivalent if and only if
there is a finite sequence in $\Lambda_i$ from one to the other such
that each consecutive pair satisfies this condition. Thus the $E_{i,h}$ are uniformly \ce{}

Each $E_{i,h}$ contains $E\upharpoonright \Lambda_i$. For every pair
$x,y\in \Lambda_i$ with $\neg(x\,E\,y)$, choose a $u$ witnessing this.
Since there are fewer than $\kappa$ such pairs, we can fix $h_i<\kappa$
strictly above all these witnesses. For $h\geq h_i$ the generating pairs
themselves form $E\upharpoonright \Lambda_i$, so that
\[
                    E_{i,h}=E\upharpoonright \Lambda_i.
\]

Code the even ordinals as $b_i$ and $b_{i,h,z}$ for $i,h,z<\kappa$,
with both the coding function and its inverse \comp. For $x\in\Lambda_i$ let
\[
             R_x=\{b_i\}\cup\{b_{i,h,z}:h<\kappa,\ z\in \Lambda_i,\ x\,E_{i,h}\,z\}.
\]
If $x,y\in\Lambda_i$ and $x\,E\,y$, then $R_x=R_y$ since each $E_{i,h}$
is an equivalence relation containing $E\upharpoonright\Lambda_i$.
If $x,y\in\Lambda_i$ and $\neg(x\,E\,y)$, then $b_{i,h_i,y}\in R_y\setminus R_x$.
If $x$ and $y$ belong to different parts of the partition, $R_x$ and
$R_y$ are nonempty and disjoint.

As in Case~(1), let $\ell(e,s)=\varnothing$ until an even ordinal enters
$V_e$. Let $i$ be the first subscript of the least even ordinal at the
first such stage, and let $\ell(e,s)=\Lambda_i$ from that stage on.
If $V_e=R_x$ for some $x$, then $x\in\Lambda_i$. If $V_e\ne R_x$ for
all $x\in\Lambda_i$, then by regularity there is a $\rho<\kappa$ such that $V_{e,s}\cap\rho\ne R_{x,s}\cap\rho$ for
every $x\in\Lambda_i$ and all sufficiently large $s$. If $V_e$ contains
no even ordinal, it differs from every $R_x$ and $\ell(e,s)$ is always
empty.

In particular, for $E=F_N$ we take $\Lambda_x=\{(x,0),(x,1)\}$ for
each $x<\kappa$.

In each case Lemma~\ref{extension} gives numberings in which every index
outside $J$ is in a singleton class. In Case~(2) this also holds for $*$.
Hence $\theta_{\alpha_i}=E\oplus\Id$ for every $i<\kappa$.
\end{proof}

\begin{corollary}\label{fried}
The family $\C$ has $\kappa$ many inequivalent Friedberg numberings and
$\kappa$ many inequivalent positive undecidable numberings. In each case
the numberings can be chosen to form a uniformly \comp\ sequence
satisfying~\eqref{disj}, all with the same kernel.
\end{corollary}
\begin{proof}
Apply Theorem~\ref{realization}(1) first with $E=\Id$ and then with
$E=F_K$. In the second case deciding the
equivalence of $(x,0)$ and $(x,1)$ in the first column would decide whether
$x\in K$. All these numberings are minimal by Corollary~\ref{positive}.
\end{proof}

By the next proposition, the degree of a $\kappa$-ceer in $\Ceers$
does not determine whether it is the kernel of a numbering in $\Com(\C)$.

\begin{proposition}\label{presentation}
There is a $\kappa$-ceer $J\equiv J\oplus\Id$ such that $J\oplus\Id$
is the kernel of a \comp\ numbering of $\C$, but $J$ is not.
\end{proposition}
\begin{proof}
By Theorem~\ref{realization}(1) it suffices to find $J\equiv J\oplus\Id$
with no \comp\ class. Indeed, for a positive $\alpha\in\Com(\C)$ the
class of an index of $\varnothing$ is \ce\ by positivity, and its
complement $\{x:\alpha(x)\ne\varnothing\}$ is \ce\ since $\alpha$ is \comp.

By a \comp\ bijection we identify $\kappa$ with the set of vertices
$c_{a,n}$ and $d_{e,n}$, where $a,e<\kappa$ and $n<\omega$.
Write $c_a=c_{a,0}$ and $d_e=d_{e,0}$. Let
$\sigma(c_{a,n})=c_{a,n+1}$ and $\sigma(d_{e,n})=d_{e,n+1}$.
If $\varphi_e(e)\downarrow=v$, add the edges
$d_{e,n}\to\sigma^n(v)$ for all $n<\omega$. Let $x\,J\,y$ if and
only if $x$ and $y$ lie in the same connected component of the
underlying undirected graph. The edge relation is \ce, so the
existence of a finite undirected path is a \ce\ condition.
Hence $J$ is a $\kappa$-ceer.

Two vertices are $J$-equivalent if and only if some vertex is reachable
from both by finite directed paths, possibly of length zero. Indeed,
each vertex has at most one immediate successor. Thus any two vertices
reachable from the same vertex lie on the same forward path, so one
is reachable from the other. It follows that having a common reachable
vertex is transitive, and this relation contains every edge.

The map $\sigma$ is an isomorphism onto the subgraph induced by its range,
which is closed under successors. Hence $\sigma$ reduces $J$ to itself.
The $c_a$ are distinct terminal vertices outside this range, so they
are pairwise $J$-inequivalent and none is $J$-equivalent to a vertex
in the range. Thus $\sigma$ on the first column and $a\mapsto c_a$ on
the second reduce $J\oplus\Id$ to $J$.

Every \comp\ function $f$ has a fixed point modulo $J$. Indeed, if
$e$ is an index for $x\mapsto f(d_x)$, then $d_e\,J\,f(d_e)$. If a
class were \comp, mapping it to a fixed element outside it and its
complement to a fixed element in it would contradict this property.
\end{proof}

\subsection{Splitting a noncomputable set}

We use the following lemma in the proof of Theorem~\ref{countcontrast}(1).

\begin{lemma}\label{splitnoncomp}
If $N\subseteq\kappa$ is co-\ce\ and is not \comp, there is a uniformly
\comp\ partition $(P_i)_{i<\kappa}$ of $\kappa$ such that $N\cap P_i$ is
not \comp\ for any $i<\kappa$.
\end{lemma}
\begin{proof}
Work in $L$. At each step of the proof we group the points between
successive members of a closed unbounded set and record which elements
of $N$ belong to each group.

Let $(H_y)_{y<\kappa}$ be pairwise disjoint \fin\ subsets of $\kappa$
such that a code for $H_y$ can be computed uniformly in $y$.
In the first step we let $H_y=\{y\}$.
Let $h(y)$ be the least code of $N\cap H_y$ in our enumeration of
$L_\kappa$. For a \comp\ set $P$, we say that $h$ is \comp\ on $P$ if
some \comp\ function agrees with $h$ on $P$. A uniformly \comp\ partition
$(P_i)_{i<\kappa}$ of $\kappa$ \emph{splits} $h$ if $h$ is \comp\ on
none of the $P_i$. When $H_y=\{y\}$ for all $y$, $h$ is \comp\ on $P_i$
if and only if $N\cap P_i$ is \comp.

Put $A=\kappa\setminus N$, and let $h_s(y)$ be the least code of
$H_y\setminus A_s$. By regularity, for each $y$ we have
$H_y\setminus A_s=H_y\setminus A=N\cap H_y$ for all sufficiently large $s$.
Moreover, once $h_s(y)=h(y)$, this equality persists, since $A_s$ is increasing.

We define a \comp\ function $g$ by recursion. For each $j=\pair{i,e}$
we seek a $y$ with $g(y)=j$ such that $\varphi_e(y)$ is undefined or
differs from $h(y)$. Let $g(s)$ be the least $j=\pair{i,e}\leq s$ such that
\[
        (\forall y<s)\,[g(y)=j\ \Longrightarrow\
                         \varphi_{e,s}(y)\mathord\downarrow=h_s(y)] .
\]
Since $g(y)\leq y<s$ for $y<s$, the condition holds for $j=s$.
If for each $j$ there is a witness $y$ to divergence or disagreement as above, the sets
$P_i=\{y:(\exists e)\ g(y)=\pair{i,e}\}$ form a uniformly \comp\
partition which splits $h$.

Suppose that no uniformly \comp\ partition splits $h$. Take the least
$j=\pair{i,e}$ such that $\varphi_e(y)\mathord\downarrow=h(y)$ whenever
$g(y)=j$. For each $j'=\pair{i',e'}<j$ fix $y_{j'}$ with $g(y_{j'})=j'$
such that $\varphi_{e'}(y_{j'})$ is undefined or differs from $h(y_{j'})$.
By regularity there is a $\gamma>j$ below $\kappa$ such that $y_{j'}<\gamma$
and $h_s(y_{j'})=h(y_{j'})$ for all $j'<j$ and $s\geq\gamma$. Hence
$g(s)\geq j$ for all $s\geq\gamma$.

We claim that $D=\{s\geq\gamma:g(s)=j\}$ is closed unbounded. If it were
bounded, the condition for $j$ in the definition of $g(s)$ would hold for
all sufficiently large $s$ by regularity. Hence $g(s)=j$ for all such $s$,
a contradiction. If $\delta$ is a limit point of $D$ and $g(y)=j$ for
$y<\delta$, choose $s\in D$ with $y<s<\delta$. Then
\[
                h_s(y)=\varphi_{e,s}(y)=\varphi_e(y)=h(y).
\]
Hence $\varphi_{e,\delta}(y)\mathord\downarrow=h_\delta(y)$ for every
such $y$, so $g(\delta)=j$.
With $j$ and $\gamma$ as parameters, $D$ is \comp. Taking $\varphi_e$ on
$D$ and $0$ elsewhere gives a \comp\ function agreeing with $h$ on $D$.

List $D$ increasingly as $(d_\xi)_{\xi<\kappa}$, finding the least
element and each successor by search and taking suprema at limits. Put
\[
        I_\xi=(d_\xi,d_{\xi+1}),\qquad \widetilde H_\xi=\bigcup_{y\in I_\xi}H_y .
\]
The codes for the new disjoint \fin\ sets are uniformly \comp. Put
$p(y)=\xi$ if $y\in I_\xi$, and $p(y)=0$ otherwise. To compute $p(y)$,
find the least $\eta$ with $d_\eta\geq y$. If $y\in I_\xi$, then
$\xi\leq d_\xi<y$. Let $\widetilde h$ be the function corresponding
to the $\widetilde H_\xi$. A uniformly \comp\ partition splitting
$\widetilde h$ would give one splitting $h$ by taking inverse images
under $p$. Indeed, suppose
$h$ were \comp\ on $p^{-1}(P)$ for one of the parts $P$. For $\xi\in P$,
we could compute the least code for the union of the sets coded by $h(y)$
for $y\in I_\xi$, and for $\xi\notin P$ return $0$. This would make
$\widetilde h$ \comp\ on $P$. The same argument shows that $p^{-1}(P)$
is nonempty. Thus no uniformly \comp\ partition splits $\widetilde h$.

Starting with the singletons, we repeat the argument for $n<\omega$,
writing $H^n_y,h^n,D_n$ for the data at step $n$. In $L$ we choose, for
each $n$, indices of the sequence $(H^n_y)_{y<\kappa}$, of the closed
unbounded set $D_n$ and of a \comp\ function which agrees with $h^n$ on
$D_n$. These choices need not be uniform in $n$. By Lemma~\ref{L},
the sequence of these triples of indices together with
the restrictions $h^n\upharpoonright(\min D_n+1)$, $n<\omega$, belongs
to $L_\kappa$.

We can now decide whether $x\in N$. Start with $y=x$ at step $0$. If
$y\leq\min D_n$ or $y\in D_n$, compute $h^n(y)$ and decide whether $x$
belongs to the set coded by $h^n(y)$. Otherwise replace $y$ by the index $\xi$ of its
interval and pass to step $n+1$. At every step we have $x\in H^n_y$.
Since $\xi<y$, the ordinal $y$ strictly decreases each time we pass to
the next step. Thus the computation on each input terminates after
finitely many steps. The sequence of indices and initial segments
chosen in $L$ serves as a single parameter in $L_\kappa$ for all inputs.
This contradicts the choice~of~$N$.
\end{proof}

\begin{corollary}\label{partition}
For every unbounded co-\ce\ set $C\subseteq\kappa$ there is a uniformly
\comp\ partition $(P_i)_{i<\kappa}$ of $\kappa$ with
$|C\cap P_i|=\kappa$ for every $i<\kappa$.
\end{corollary}
\begin{proof}
If $C$ is not \comp, apply Lemma~\ref{splitnoncomp}. Each $C\cap P_i$
is constructible. If it had size less than $\kappa$, it would belong
to $L_\kappa$ by Lemma~\ref{L}(2) and hence be \comp. If $C$ is
\comp, take the images of the columns of $\kappa\times\kappa$ under
a \comp\ bijection onto $C$ and add $\kappa\setminus C$ to the first
part. On $C$ the inverse is \comp\ by search.
\end{proof}

For comparison with the maximal c.e.\ set used in the proof of
Theorem~\ref{countcontrast}(2), let $B$ be \ce\ with
$|\kappa\setminus B|=\kappa$. Apply Corollary~\ref{partition} to
$C=\kappa\setminus B$. Then $W=B\cup P_0$ is \ce\ and both
$W\setminus B$ and $\kappa\setminus W$ have size $\kappa$.
Thus no \ce\ set with unbounded complement is maximal modulo bounded sets.
More generally, Lerman and Simpson~\cite[pp.~236--237]{LermanSimpson1973}
proved that there are no maximal $\alpha$-r.e.\ sets for any uncountable
admissible ordinal $\alpha$.

\section{Principal ideals and minimal degrees}
\label{ideals}

Suppose $f$ reduces $\beta$ to $\alpha$ and $\theta_\alpha=F_N\oplus\Id$.
Since $\beta$ is onto, the range of $f$ omits at most one index from
each two-element class and no other index. We describe the principal
ideal generated by $\degof{\alpha}$ in terms of the omitted indices
and prove Theorem~\ref{countcontrast}.

For classical examples of minimal numberings which are not positive and
of ideals with no minimal elements see
Khutoretskii~\cite[Corollaries~2 and 4]{Khutoretskii1969Existence},
Badaev and Goncharov~\cite[pp.~31 and~33]{BadaevGoncharov2000},
Badaev~\cite[Theorems~1.2 and 2.4]{Badaev1992Minimal} and
Bazhenov and Kalmurzaev~\cite[Propositions~5.1 and 5.2]{BazhenovKalmurzaev2019}.

\begin{definition}\label{omissions}
For $x<\kappa$ let
\[
       t(x,0)=\operatorname{ev}(\operatorname{ev}(x)),\qquad
       t(x,1)=\operatorname{ev}(\operatorname{od}(x)).
\]
Thus $t(x,b)$ codes the pair $(x,b)$ in the first column of $F_N\oplus\Id$.

Let $\alpha\in\Com(\C)$ have kernel $F_N\oplus\Id$. For a pair
$D=(D_0,D_1)$ of disjoint subsets of $N$ which are co-\ce\ as subsets of
$\kappa$, put
\[
                    W_D=\kappa\setminus\{t(x,b):b<2,\ x\in D_b\}.
\]
Then $D_b=\{x:t(x,b)\notin W_D\}$. Since $W_D$ is \ce\ and contains
the second column, we can choose a \comp\ surjection $g_D$ from $\kappa$
onto $W_D$. Put $\beta_D=\alpha\circ g_D$ and
\[
         \IN=\{Y\subseteq N:(\exists X\in\C)\,Y\subseteq X\subseteq N\}.
\]
\end{definition}

Any two choices $g_D,g'_D$ give equivalent numberings. Indeed, given $m$,
we can find $m'$ with $g'_D(m')=g_D(m)$, and conversely.

A set $Y\subseteq N$ belongs to $\IN$ if and only if it is effectively
separable from $\kappa\setminus N$. In particular, $\IN$ is closed under
subsets and finite unions. If $x\in H_b\setminus D_b$, then a reduction
of $\beta_D$ to $\beta_H$ must replace $t(x,b)$ by $t(x,1-b)$.
The next theorem characterizes reducibility in terms of the set of
$x$ for which such a replacement is necessary.

\begin{theorem}\label{idealdescription}
Let $\alpha\in\Com(\C)$ with $\theta_\alpha=F_N\oplus\Id$. Then the principal
ideal generated by $\degof{\alpha}$ consists of the degrees of the
$\beta_D$, and
\[
 \beta_D\kle\beta_H \quad\Longleftrightarrow\quad
 (H_0\setminus D_0)\cup(H_1\setminus D_1)\in\IN. \tag{2}\label{order}
\]
Joins are given by coordinatewise intersections. Two such degrees have a
common lower bound if and only if
\[
                  (D_0\cap H_1)\cup(D_1\cap H_0)
                       \in\IN. \tag{3}\label{compat}
\]
Whenever they have a common lower bound, they have a meet.
\end{theorem}
\begin{proof}
Suppose $\beta=\alpha\circ g$ for some \comp\ $g$. Then $\ran(g)$ is
\ce\ and meets every $\theta_\alpha$-class. It contains every singleton
class and at least one element of each two-element class. Thus
$\ran(g)=W_D$ for $D_b=\{x:t(x,b)\notin\ran(g)\}$, giving
$\beta\equiv\beta_D$. Conversely, each $W_D$ meets every class, so that
$\beta_D$ is a numbering of $\C$.

Suppose $f$ reduces $\beta_D$ to $\beta_H$. Enumerate $x$ into $X$ if for
some $m$ and $b<2$ we have
\[
            g_D(m)=t(x,b),\qquad g_H(f(m))=t(x,1-b).
\]
Then $X$ is \ce\ and $X\subseteq N$. If $x\in H_b\setminus D_b$, then
$t(x,b)\in W_D\setminus W_H$. For every $m$ with $g_D(m)=t(x,b)$ we
must therefore have $g_H(f(m))=t(x,1-b)$, so $x\in X$. Hence $X$
witnesses the right-hand side of~\eqref{order}.

Conversely, given a \ce\ set $X\subseteq N$ witnessing the right-hand side
of~\eqref{order}, on input $m$ search for a $y$ with $g_H(y)=g_D(m)$. If
$g_D(m)=t(x,b)$ and $x$ enters $X$, begin a second search in parallel
for a $y$ with $g_H(y)=t(x,1-b)$. Return the first $y$ found by either
search. If the first search fails, $x\in H_b\setminus D_b$, so the
second search succeeds. Since $X\subseteq N$, either search gives a
correct value. For the assertion about joins, observe that
$\beta_D\oplus\beta_H=\alpha\circ g$ for a \comp\ function $g$ with
range $W_D\cup W_H=W_{(D_0\cap H_0,D_1\cap H_1)}$.

Suppose that $\beta_G$ is a common lower bound. Let $X_D$ and $X_H$
be \ce\ subsets of $N$ witnessing~\eqref{order} for $\beta_G\kle\beta_D$
and $\beta_G\kle\beta_H$, respectively. If $x\in D_0\cap H_1$, then
$x\notin G_0$ or $x\notin G_1$, whence $x\in X_D\cup X_H$. The same
argument applies to $D_1\cap H_0$. Thus $X_D\cup X_H$
witnesses~\eqref{compat}.

Conversely, suppose $X$ witnesses~\eqref{compat}. Let
\[
                     G_b=(D_b\cup H_b)\setminus X\qquad(b<2).
\]
Then $G_0,G_1$ are disjoint co-\ce\ subsets of $N$ and $X$ witnesses both
reductions from $\beta_G$. For any other common lower bound $\beta_J$,
the union of the two witnessing \ce\ sets contains $G_b\setminus J_b$
for both $b<2$ and is contained in $N$. Thus $\beta_J\kle\beta_G$, as
desired.
\end{proof}

\begin{corollary}\label{paircrit}
The numbering $\alpha$ is minimal if and only if every co-\ce\ subset of
$N$ belongs to $\IN$.
\end{corollary}
\begin{proof}
We have $\alpha\equiv\beta_{(\varnothing,\varnothing)}$. For necessity
apply~\eqref{order} to $\alpha\kle\beta_{(D_0,\varnothing)}$. Conversely,
if $D_0,D_1\in\IN$ then $D_0\cup D_1\in\IN$, so $\alpha\kle\beta_D$.
\end{proof}

\subsection{Counting minimal degrees below a negative numbering}
Suppose now that $N$ is co-\ce, so that $\alpha$ is negative. We first
describe all the minimal degrees below or equal to $\degof{\alpha}$. For
each \comp\ set $U\subseteq\kappa$, put
\[
                      D(U)=(N\cap U,N\setminus U).
\]
We claim that the minimal degrees are precisely those of the $\beta_{D(U)}$
and that
\[
 \beta_{D(U)}\equiv\beta_{D(V)}
 \quad\Longleftrightarrow\quad
 N\cap(U\mathbin{\triangle}V)\text{ is $\kappa$-computable}.
\]

Indeed, $W_{D(U)}$ meets every class exactly once. Hence, if $g$ is a
\comp\ bijection from $\kappa$ onto $W_{D(U)}$, then $\alpha\circ g$
is a Friedberg numbering equivalent to $\beta_{D(U)}$. Conversely,
given $D$, choose a \comp\ set $U$ containing $D_0$ and disjoint from
$D_1$ as follows. On input $x$, wait for the first stage at which $x$
appears in at least one of the two complements. Put $x$ into $U$ if and
only if at that stage $x$ has been enumerated into $\kappa\setminus D_1$
but not into $\kappa\setminus D_0$. Then $D_b\subseteq D(U)_b$ for
both $b$, so $\beta_{D(U)}\kle\beta_D$. This proves the first assertion.
For the second, note that for either reduction the set on the right
in~\eqref{order} is
$Y=N\cap(U\mathbin{\triangle}V)$. If $Y\in\IN$, choose $X\in\C$ with
$Y\subseteq X\subseteq N$. Then $Y=X\cap(U\mathbin{\triangle}V)$ is \ce\ as
well as co-\ce, hence \comp. Conversely, if $Y$ is \comp, take $X=Y$.

\begin{proof}[Proof of Theorem~\ref{countcontrast}]
(1) By Theorem~\ref{realization}(2), for every co-\ce\ set $N$ there is
a \comp\ numbering of $\C$ with kernel $F_N\oplus\Id$. If $N$ is
\comp, all the $\beta_{D(U)}$ have the same degree. Otherwise take a
partition $(P_i)_{i<\kappa}$ as in Lemma~\ref{splitnoncomp}. For $i\ne j$
the set $N\cap(P_i\mathbin{\triangle}P_j)$ cannot be \comp, since
intersecting it with $P_i$ would give $N\cap P_i$. Thus the
$\beta_{D(P_i)}$ give $\kappa$ different minimal degrees. There are at most
$\kappa$ degrees altogether.

(2) Take a maximal c.e.\ set $B$~\cite[Theorem~2]{Friedberg1958} and
let $N=\omega\setminus B$. Applying maximality to $B\cup W$ for each
c.e.\ set $W$, we see that either $N\cap W$ or $N\setminus W$ is finite.
Thus $N$ is cohesive. It is also immune, since an infinite c.e.\ subset
of $N$ could be split into two infinite c.e.\ sets. We
first show that $F_N\oplus\Id$ is the kernel of a computable numbering
$\alpha$ of $\mathcal C_\omega$. For $x<\omega$, put
\[
 \alpha(t(x,0))=\{2x\},\qquad
 \alpha(t(x,1))=
 \begin{cases}
   \{2x,2x+1\} & \text{if }x\in B,\\
   \{2x\} & \text{if }x\notin B.
 \end{cases}
\]
Enumerate $2x+1$ into $\alpha(t(x,1))$ when $x$ enters $B$. On the
second column we need a computable Friedberg numbering of the family
of all remaining c.e.\ sets.

By Kummer's criterion~\cite{Kummer1990}, it suffices to partition this
family into two computable families such that the first has a computable
Friedberg numbering and contains infinitely many extensions of each
finite subset of a member of the second. Let the first family consist
of all finite sets of odd size except the singletons $\{2x\}$. We can
enumerate these sets in order of their canonical indices. Every finite
set has infinitely many extensions of odd size at least three.

We give a computable numbering of the second family, allowing repetitions.
Include $\varnothing$ and every two-element set other than the pairs
$\{2x,2x+1\}$. For each $x$ enumerate the set $\{2x,2x+1\}$, adding
$2x+2$ and $2x+3$ if $x$ enters $B$. Finally, for each $e$, wait until
$W_e^\omega$ has at least four elements, enumerate four of them and then
enumerate the others in pairs. If $W_e^\omega$ is finite of odd size
at least five, the last element is omitted. This procedure for the
$W_e^\omega$ gives precisely $\varnothing$, the finite sets of even
size at least four and the infinite c.e.\ sets. Thus the two families
form the required partition.

The proof of Theorem~\ref{idealdescription} also applies to computable
numberings of $\mathcal C_\omega$. Since
$N$ is cohesive, each of the disjoint co-c.e.\ sets $D_0,D_1$ is finite
or cofinite in $N$. Since $N$ is immune, $\mathcal I_N$ consists of the
finite subsets of $N$. By~\eqref{order}, the only possibilities for $D$,
up to equivalence of the corresponding numberings, are
\[
                     (\varnothing,\varnothing),\qquad
                     (N,\varnothing),\qquad
                     (\varnothing,N).
\]
Indeed, at most one of $D_0,D_1$ can be cofinite in $N$, and finite
changes preserve the degree. The first pair gives the greatest degree.
The other two give incomparable degrees by~\eqref{order}, since either
reduction would imply $N\in\IN$. Both are Friedberg degrees, since for
either pair $D$ the numbering $\alpha\circ g$ is one-to-one for every
computable bijection $g$ from $\omega$ onto $W_D$.
\end{proof}

\subsection{Minimal degrees with neither positive nor negative representatives}

By Corollary~\ref{paircrit}, $\alpha$ is minimal if every co-\ce\
subset of $N$ has size less than $\kappa$. The next lemma gives such
an $N$ of size $\kappa$.

\begin{lemma}\label{immune}
There is a set $N\subseteq\kappa$ of size $\kappa$ such that every
co-\ce\ subset of $N$ has size less than $\kappa$. Moreover, $N$
can be chosen to have a uniformly \comp\ approximation
$(N_s)_{s<\kappa}$ with $N_s(x)=N(x)$ for each $x<\kappa$ and all
sufficiently large $s$.
\end{lemma}
\begin{proof}
We first define $N$ by recursion, using the relation $x\in W_e$.
Order the requirements $P_e,Q_e$, $e<\kappa$, effectively in order
type $\kappa$. Each requirement acts at most once. The requirement
$Q_e$ puts some $x$ into $N$. If $|\kappa\setminus W_e|=\kappa$,
$P_e$ ensures that some $x\notin W_e$ does not belong to $N$.

Proceed in increasing order of $x<\kappa$. Among the requirements
of priority at most $x$ which have not yet acted, choose the first
which is either a $Q_e$ or a $P_e$ with $x\notin W_e$. The chosen
requirement acts on $x$. In the first case put $x$ into $N$. In the
second case, or if there is no such requirement, leave $x$ out of $N$.

Every $Q_e$ acts, as does each
$P_e$ with $|\kappa\setminus W_e|=\kappa$, since the requirements of
higher priority use fewer than $\kappa$ ordinals. Thus $|N|=\kappa$
and $N$ contains no co-\ce\ set of size $\kappa$.

Define $N_s$ by the same recursion with $W_{e,s}$ in place of $W_e$.
To compute $N_s(x)$ it suffices to carry out the recursion through
$x$. The set of pairs $(e,y)$ with $y\leq x$ and $P_e$ of priority
at most $x$ is \fin. By regularity there is a stage after which
$y\in W_{e,s}$ if and only if $y\in W_e$ for all these pairs
simultaneously. Hence $N_s(x)=N(x)$ from that stage on.
\end{proof}

\begin{theorem}\label{nonpos}
There are $\kappa$ pairwise inequivalent minimal \comp\ numberings of $\C$
which are neither positive nor negative. Moreover, they can be chosen
with the same $2$-bounded kernel.
\end{theorem}
\begin{proof}
Take $N$ from Lemma~\ref{immune}. It is $\Pi_2$, since $x\in N$ if and
only if $N_s(x)=1$ for arbitrarily large $s<\kappa$. Since $|N|=\kappa$,
the lemma implies that $N$ is not co-\ce{} If $N$ were \ce, we could
recursively choose from its enumeration a point strictly above the
supremum of the earlier choices. This would give a \comp\ subset of $N$
of size $\kappa$, since the sequence is cofinal and we can decide
membership in its range by waiting until it reaches or passes the input.

Apply Theorem~\ref{realization}(3) to $F_N$ and let $\alpha$ be any
of the resulting numberings. Every co-\ce\ subset of $N$ is
constructible and of size less than $\kappa$, so it belongs to
$L_\kappa$ and hence to $\IN$. Thus $\alpha$ is minimal by
Corollary~\ref{paircrit}. Since $t(x,0)$ and $t(x,1)$ are
$\theta_\alpha$-equivalent if and only if $x\in N$, the numbering
$\alpha$ is neither positive nor negative. Both properties are
preserved downwards under reductions, so no representative of
$\degof{\alpha}$ is positive or negative.
\end{proof}

\subsection{Disjoint ideals without minimal elements}

We construct $\alpha\in\Com(\C)$ such that, whenever $f$ reduces
a numbering $\beta$ of $\C$ to $\alpha$, there is an $e<\kappa$ with
\[
       t(\pair{e,i,y},b)\in\ran(f)
                \qquad(i,y<\kappa,\ b<2).
\]
By omitting some of these indices we obtain degrees strictly below
$\degof{\beta}$.

Let $\mathcal D$ consist of all pairs $A=(A_0,A_1)$ of disjoint
co-\ce\ subsets of $\kappa$, ordered by reverse inclusion in both
coordinates. Thus $(\varnothing,\varnothing)$ is greatest and joins are
given by coordinatewise intersections. Call $A,H\in\mathcal D$
\emph{compatible} if
\[
                       A_0\cap H_1=A_1\cap H_0=\varnothing.
\]
For compatible pairs the coordinatewise union is in $\mathcal D$ and gives
their meet. Incompatible pairs have no common lower bound in $\mathcal D$.

\begin{theorem}\label{no-min}
There are $\kappa$ pairwise disjoint principal ideals in $\R(\C)$
containing no minimal elements. Their generators have representatives with
the same $2$-bounded kernel.

Moreover, for every $\mathbf b$ in any of these ideals there is an
embedding of $\mathcal D$ into $\R(\C)$ taking $(\varnothing,\varnothing)$
to $\mathbf b$ and preserving all binary joins and the meets of compatible
pairs. The images of incompatible elements have no common lower bound
in $\R(\C)$.

Consequently, each such $\mathbf b$ is the greatest element of a copy
of the lattice $(\C,\subseteq,\cup,\cap)$ whose binary joins and meets
are computed in $\R(\C)$. There are also $\kappa$ degrees strictly
below $\mathbf b$ whose principal ideals are pairwise disjoint.
\end{theorem}
\begin{proof}
The function $t$ of Definition~\ref{omissions} maps $\kappa\times 2$
onto the first column of $F_N\oplus\Id$. Since $t$ is independent of
$N$, we may use it to define $N$. Write $t(e,i,y,b)$ for
$t(\pair{e,i,y},b)$. We choose $N$ so that if $W_e$ meets every
class of $F_N\oplus\Id$, then $t(e,i,y,b)\in W_e$ for all
$i,y<\kappa$ and $b<2$. Put
\[
 \begin{aligned}
 \operatorname{Full}(e) &\quad\Longleftrightarrow\quad
    (\forall j,z<\kappa)(\forall b<2)\ t(e,j,z,b)\in W_e,\\
 \pair{e,i,y}\in N &\quad\Longleftrightarrow\quad \operatorname{Full}(e)\ \land\ y\notin K .
 \end{aligned}
\]
The condition $y\notin K_s\ \land\ (\forall b<2)\,t(e,j,z,b)\in W_e$
is uniformly \ce{} Since $\pair{e,i,y}\in N$ if and only if this
condition holds for all $j,z,s<\kappa$, the set $N$ is $\Pi_2$.
Apply Theorem~\ref{realization}(3) to $F_N$. By~\eqref{disj} the resulting
principal ideals are pairwise disjoint.

Fix one of the resulting numberings $\alpha$ and a degree $\mathbf b\kle\degof{\alpha}$.
By Theorem~\ref{idealdescription}, $\mathbf b=\degof{\beta_D}$ for some
$D$. Take $e$ with $W_e=W_D$. We claim that $\operatorname{Full}(e)$ holds.
Indeed, if $t(e,j,z,b)\notin W_e$ for some $j,z,b$, then
$\pair{e,j,z}\notin N$ by definition of $N$. Hence $\{t(e,j,z,b)\}$
is a $\theta_\alpha$-class disjoint from $W_D$, contradicting the
surjectivity of $\beta_D$. Thus $\pair{e,j,z}\notin D_0\cup D_1$
for all $j,z<\kappa$.

For each $i<\kappa$ let
\[
                          C_i=\{\pair{e,i,y}:y\notin K\}.
\]
Then $C_i\subseteq N$ and $C_i\notin\IN$. Indeed, if $C_i\subseteq X\subseteq N$
with $X$ \ce, the $(e,i)$-section of $X$ would be exactly $\kappa\setminus K$,
making $K$ \comp.

For $A\in\mathcal D$ let
\[
  D_b^A=D_b\cup\{\pair{e,i,y}:i\in A_b,\ y\notin K\}
        \quad(b<2),\qquad
  \mathbf c_A=\degof{\beta_{D^A}}.
\]
The added sets are co-\ce\ by the displayed formula. They are disjoint from
one another and from $D_0\cup D_1$. Thus $\mathbf c_A\kle\mathbf b$ and
$\mathbf c_{(\varnothing,\varnothing)}=\mathbf b$.

If $H_b\subseteq A_b$ for both $b$, then $\mathbf c_A\kle\mathbf c_H$.
Conversely, if $i\in H_b\setminus A_b$, then $D_b^H\setminus D_b^A$
contains $C_i$, so~\eqref{order} gives $\mathbf c_A\nle\mathbf c_H$.
Thus the map is an order embedding. The operation $A\mapsto D^A$ commutes with
coordinatewise intersections, giving preservation of joins. For compatible
pairs it also commutes with coordinatewise unions, so the meet calculation
in Theorem~\ref{idealdescription} applies with $X=\varnothing$. For
incompatible pairs the set in~\eqref{compat} contains some $C_i$,
so there is no common lower bound.

Finally, $X\mapsto\mathbf c_{(\kappa\setminus X,\varnothing)}$ gives the
asserted copy of the lattice. The pairs $(\{i\},\kappa\setminus\{i\})$, for $i<\kappa$,
give $\kappa$ degrees strictly below $\mathbf b$ no two of which have a
common lower bound. Since $\mathbf b$ was arbitrary, none of these ideals
contains a minimal element.
\end{proof}

\begin{remark}
The semilattice $\R(\C)$ itself has $\kappa$ minimal elements. Thus
Theorem~\ref{no-min} does not give a \comp\ family without minimal
numberings. Within each of the ideals constructed above, any two
degrees with a common lower bound have a meet
by Theorem~\ref{idealdescription}. This implication fails in every
nontrivial Rogers semilattice by Theorem~\ref{main}.
\end{remark}

\section*{Declarations}

\subsection*{Funding}
The work was funded by the Science Committee of the Ministry of Science
and Higher Education of the Republic of Kazakhstan (Grant No.~AP32715415).
The work was also supported by Nazarbayev University Faculty Development
Competitive Research Grants 201223FD8823. Bazhenov was supported by
Nanyang Technological University Start-Up Grant.

\subsection*{Author contributions}
All authors made substantial contributions to the conception and design
of the study. Each author drafted the manuscript or revised it critically
for important intellectual content and approved the version to be submitted.

\subsection*{Competing interests}
The authors declare no competing interests.

\subsection*{Declaration of generative AI use}
The authors conceived the research program and developed the overall
proof strategies. ChatGPT-6.3 assisted in working out the technical
details of the proofs, checking intermediate arguments and references,
and preparing the manuscript in \LaTeX. The authors also used
Claude Opus~5.6 to review earlier drafts. The authors reviewed and edited the manuscript
and take full responsibility for its content.

\bibliographystyle{alpha}
\begingroup
\small
\interlinepenalty=10000
\bibliography{Kappa_numberings_shortened}
\endgroup

\bigskip
\noindent
\begin{minipage}{\textwidth}
\small\raggedright
\newcommand{\authoremail}[1]{\href{mailto:#1}{\mbox{#1}}}
(N.~Bazhenov, corresponding author) Nanyang Technological University, 21 Nanyang Link,
637371, Singapore\\
\authoremail{nikolay.bazhenov@ntu.edu.sg}

\medskip
(M.~Mustafa) School of Computing and Artificial Intelligence (SCAI),
Nazarbayev University, 53~Qabanbaybatyr Avenue, Astana, 010000, Kazakhstan\quad
\authoremail{manat.mustafa@nu.edu.kz}

\medskip
(N.~Yerimbet) School of Computing and Artificial Intelligence (SCAI),
Nazarbayev University, 53~Qabanbaybatyr Avenue, Astana, 010000, Kazakhstan\quad
\authoremail{nuraly.yerimbet@nu.edu.kz}
\end{minipage}

\end{document}